\documentclass[11pt]{amsart}
\usepackage[T1]{fontenc}
\usepackage{lmodern}
\usepackage[margin=1.05in]{geometry}
\usepackage{amsmath,amssymb,amsthm,mathtools}
\usepackage{microtype}
\usepackage[hidelinks]{hyperref}
\hypersetup{pdftitle={Periods and central L-derivatives for unitary groups},pdfauthor={Congling Qiu}}
\usepackage{enumitem}
\usepackage{needspace}
\makeatletter
\renewcommand{\paragraph}{\@startsection{paragraph}{4}%
  \z@\z@{-\fontdimen2\font}{\normalfont\bfseries}}
\makeatother
\usepackage{aliascnt}
\usepackage[nameinlink,noabbrev]{cleveref}
\allowdisplaybreaks[2]
\setlist{itemsep=2pt,topsep=5pt}
\newtheorem{theorem}{Theorem}[section]
\newtheorem{maintheorem}{Theorem}

\newaliascnt{proposition}{theorem}
\newtheorem{proposition}[proposition]{Proposition}
\aliascntresetthe{proposition}
\newaliascnt{lemma}{theorem}
\newtheorem{lemma}[lemma]{Lemma}
\aliascntresetthe{lemma}
\newaliascnt{corollary}{theorem}
\newtheorem{corollary}[corollary]{Corollary}
\aliascntresetthe{corollary}
\theoremstyle{definition}
\newaliascnt{assumption}{theorem}
\newtheorem{assumption}[assumption]{Assumption}
\aliascntresetthe{assumption}
\theoremstyle{remark}
\newtheorem*{remark}{Remark}
\theoremstyle{plain}
\crefname{lemma}{lemma}{lemmas}
\Crefname{lemma}{Lemma}{Lemmas}
\crefname{proposition}{proposition}{propositions}
\Crefname{proposition}{Proposition}{Propositions}
\crefname{corollary}{corollary}{corollaries}
\Crefname{corollary}{Corollary}{Corollaries}
\crefname{maintheorem}{theorem}{theorems}
\Crefname{maintheorem}{Theorem}{Theorems}
\crefname{assumption}{assumption}{assumptions}
\Crefname{assumption}{Assumption}{Assumptions}
\newcommand{\A}{\mathbb A}
\newcommand{\C}{\mathbb C}
\newcommand{\Q}{\mathbb Q}
\newcommand{\R}{\mathbb R}
\newcommand{\Pper}{\mathcal P}
\newcommand{\Herm}{\operatorname{Herm}}
\newcommand{\Diff}{\operatorname{Diff}}
\newcommand{\vol}{\operatorname{vol}}
\newcommand{\tr}{\operatorname{tr}}
\newcommand{\Tr}{\operatorname{Tr}}
\newcommand{\BC}{\operatorname{BC}}
\newcommand{\supp}{\operatorname{supp}}
\newcommand{\ddc}{dd^{c}}
\newcommand{\pet}{\mathrm{Pet}}

\numberwithin{equation}{section}
\title[Periods and central $L$-derivatives]{Periods and central $L$-derivatives for unitary groups}
\author{Congling Qiu}
\date{}
\begin{document}
\begin{abstract}
We show that the central first derivatives of the completed standard $L$-functions of a class of cuspidal automorphic representations of quasi-split unitary groups over totally real fields, with arbitrary finite ramification, are quotients of periods in the sense of Kontsevich and Zagier. Moreover, the denominators are given explicitly in terms of the real period matrices of the middle-degree cohomology of certain unitary Shimura varieties and powers of $2\pi$. Our proof builds on the work of Li and Liu on arithmetic theta lifting. The main ingredients are a continuity estimate for a pairing of curvature forms of Green currents and an expression of archimedean heights in terms of periods.
\end{abstract}
\maketitle
\setcounter{tocdepth}{1}
\tableofcontents

\section{Introduction}
\subsection{The main result}
Let $\Pper$ be the ring of periods in the sense of Kontsevich and Zagier \cite{KZ}. According to the conjecture of Deligne--Beilinson--Scholl, the leading Laurent coefficient of a motivic $L$-function at an integer belongs to $\Pper[(2\pi)^{-1}]$ (see \cite[\S3.2]{KZ}). In this paper, we study a weaker version of this prediction for central derivatives of $L$-functions associated to unitary groups, with the fraction field $\operatorname{Frac}(\Pper)$ in place of $\Pper[(2\pi)^{-1}]$. Moreover, we find explicit denominators.

Let $E/F$ be a CM extension with $d=[F:\Q]>1$, let $r$ be a positive integer, and let $W$ be a split skew-Hermitian space of dimension $2r$ over $E$. Put $G=U(W)\simeq U(r,r)$, $n=2r$ and $D=dr^2$. Let $\A_F$ and $\A_E$ be the adele rings of $F$ and $E$, respectively, and $\A_{F,\mathrm f}$ the ring of finite adeles of $F$. For a cuspidal automorphic representation $\pi$ of $G(\A_F)$ let $\Pi=\BC(\pi)$ denote its standard base change to $\mathrm{GL}_n(\A_E)$. We write $L(s,\Pi)=\prod_v L(s,\Pi_v)$, where $L(s,\Pi_v)$ is the product of the local factors at the places of $E$ above $v$, including the archimedean local factors as in \cite[Definition~3.3]{LL}.

\begin{assumption}\label[assumption]{ass:pi}
Let $\pi=\bigotimes_v\pi_v$ be an irreducible cuspidal automorphic representation of $G(\A_F)$, with standard base change $\Pi=\BC(\pi)$. Assume that:
\begin{enumerate}[label=(\roman*)]
 \item $\pi_v$ is tempered at every finite place $v$.
 \item At every real place $u$, $\pi_u$ is the scalar holomorphic discrete series of Harish--Chandra parameter
 \[
 ((n-1)/2,(n-3)/2,\ldots,(1-n)/2).
 \]
 \item $L(s,\Pi)$ has central sign $-1$.
\end{enumerate}
\end{assumption}

\begin{maintheorem}\label{thm:main}
Under \Cref{ass:pi}, we have
\[
 L'(1/2,\Pi)\in\operatorname{Frac}(\Pper).
\]
\end{maintheorem}

\begin{remark}
In fact, we give an explicit denominator in \Cref{thm:denominator} in terms of the determinants of the real period matrices of the middle-degree cohomology of certain unitary Shimura varieties and powers of $2\pi$.
\end{remark}

The condition $[F:\Q]>1$ ensures that the Shimura varieties used in the proof are proper. Unlike in the arithmetic inner product formula of Li--Liu \cite{LL}, we do not need any integral models of these Shimura varieties. In particular, we do not impose the ramification conditions on $E/F$ and $\pi$ in their work.

\subsection{Sketch of the proof}
Our starting point is the doubling formula, which expresses the central $L$-derivative in terms of the integral of a differentiated Eisenstein series against cusp forms. In the work of Liu \cite{LiuI,LiuII} and Li--Liu \cite{LL} on the arithmetic inner product formula, the Fourier coefficients of the differentiated Eisenstein series are decomposed into contributions from individual places of $F$, and are then compared with local heights.

For our purpose, we study the period property of the contributions from individual places separately. The finite-place contributions to the classical Fourier coefficients are finite $\overline{\Q}$-linear combinations of logarithms of residue field cardinalities and hence are periods. At the archimedean places, the arithmetic Siegel--Weil formula expresses the contributions in terms of integrals of star products of Kudla--Millson Green currents. On the other hand, admissible archimedean heights are periods up to a common denominator, as we prove in \Cref{sec:height}. Thus, we want to replace the former by the latter in the Fourier coefficients of the differentiated Eisenstein series without changing its pairing with the cusp forms.

The main difficulty is to show that the differences between the integrals of star products and the corresponding admissible heights form a convergent automorphic generating series in two variables.

Let $Z_1,Z_2$ be disjoint homologically trivial cycles of codimension $r$ on a compact K\"ahler manifold $X$ of dimension $2r-1$, and let $\mathfrak g_i$ be Green currents for $Z_i$, smooth away from the support of $Z_i$, with curvature forms $\xi_i$, which are exact by homological triviality. Write
\[
 I(\mathfrak g_1,\mathfrak g_2)=\frac12\int_X\mathfrak g_1*\overline{\mathfrak g_2},
\]
and let $\mathfrak g_i^{\mathrm{har}}$ be harmonic Green currents for $Z_i$, so that $I(\mathfrak g_1^{\mathrm{har}},\mathfrak g_2^{\mathrm{har}})$ is the admissible archimedean height. Let $\mathcal R$ be a continuous right inverse to $\ddc$ on smooth exact $(r,r)$-forms, where $d^c=(\partial-\bar\partial)/(2(2\pi i))$. Integration by parts gives
\begin{equation}\label{eq:intro-tail}
 I(\mathfrak g_1,\mathfrak g_2)-I(\mathfrak g_1^{\mathrm{har}},\mathfrak g_2^{\mathrm{har}})
 =\frac12\int_X\xi_1\wedge\overline{\mathcal R\xi_2}.
\end{equation}

This calculation is essentially the same as that in the proof of Li--Liu \cite[Proposition~10.1]{LL}.

The important observation for our purpose is that the difference depends only on the curvature forms. Moreover, the sesquilinear pairing
\[
 B(\xi_1,\xi_2)=\frac12\int_X\xi_1\wedge\overline{\mathcal R\xi_2}
\]
satisfies the estimate
\[
 |B(\xi_1,\xi_2)|\leq C_X\|\xi_1\|_{L^2}\|\xi_2\|_{L^2}
\]
for some constant $C_X$.

In our setting, the curvature forms of Kudla--Millson Green currents occur, up to normalization, as Fourier coefficients of Kudla--Millson theta series. Let $\Theta_{i,u}(g_i)$ be the corresponding theta series of differential forms on the compact unitary Shimura variety $X_{L,u}$ of signature $(2r-1,1)$ at $u$ (see \Cref{sec:cycles}), and let $B_u$ denote the pairing on this variety. By the above estimate and the convergence of the Fourier expansions of the theta series, the automorphic function
\[
 \mathcal J_u(g_1,g_2)=B_u\bigl(\Theta_{1,u}(g_1),\Theta_{2,u}(g_2)\bigr)
\]
has an absolutely and locally uniformly convergent double Fourier expansion, whose coefficients give the desired differences.

In the proof of the arithmetic inner product formula of Li--Liu \cite[Proposition~10.1]{LL}, one can fix one Fourier index and sum over the other before integrating against a cusp form. For our purpose, we need the convergence of the double generating series before integration against a cusp form in either variable. See the discussion in \Cref{sec:holomorphicity}.

Subtracting the appropriately normalized sum of the $\mathcal J_u$ over the archimedean places from the restriction of the differentiated Eisenstein series along the doubling embedding, we obtain an automorphic form which is holomorphic in the first variable and antiholomorphic in the second. Its classical Fourier coefficients are sums of the finite-place contributions and the admissible archimedean heights. By local theta dichotomy, this modification does not change the doubling integral.

In \Cref{sec:height}, following an idea of Hain, we express admissible archimedean heights as periods up to a denominator depending only on the de Rham--Betti comparison of the underlying variety, rather than on the cycles. Thus, the Fourier coefficients of the modified automorphic form are periods up to a common denominator. Finally, using the finite dimensionality and the algebraic structure of the space of holomorphic modular forms, we deduce \Cref{thm:main} from the period property of finitely many Fourier coefficients and of Petersson inner products.

\subsection{Structure of the paper}
In \Cref{sec:doubling}, we study the doubling integral and the Fourier expansion of the differentiated Eisenstein series, including the period property of the finite-place contributions. In \Cref{sec:data}, we recall the theory of special cycles and Kudla--Millson Green currents and study the archimedean contributions. In \Cref{sec:tails}, we construct a holomorphic modification of the differentiated Eisenstein series. In \Cref{sec:height}, we study the period property of archimedean heights. Finally, in \Cref{sec:pet}, we prove \Cref{thm:main}.

\subsection{Acknowledgements}
We thank Wei Zhang for first suggesting that, rather than relating central $L$-derivatives to heights, one could study their period property directly.

In July 2022, we considered this idea in the context of Li--Liu's work and realized that the main difficulty was to establish the convergence of the double generating series of differences. We thank Yifeng Liu for discussions at the time. The recent work of Raum \cite{Raum} on the geometric unitary Kudla conjecture motivated us to return to the question, since it resolves the convergence issue under certain level assumptions. However, we eventually took a different route.

The period property of archimedean heights established in \Cref{sec:height} originates in an idea of Richard Hain, who explained the curve case to us in private communication; see also \cite{Hain}. We thank him for this explanation.

\subsection{Use of AI}
ChatGPT was used in developing the argument and preparing this manuscript. In particular, while we were using ChatGPT to write up the argument based on Raum's theorem, it pointed out that the double generating series of differences could be obtained by applying a continuous pairing to two Kudla--Millson theta series. This led to a direct convergence argument without using Raum's theorem.

\section{The doubling integral}\label{sec:doubling}
\subsection{Notations and conventions}\label{sec:notation}
Put $F_\infty=\prod_{u\mid\infty}F_u$. For a place $v$ of $F$, put $E_v=E\otimes_F F_v$. At a finite place, let $q_v$ be the cardinality of the residue field of $F_v$, let $\mathcal O_{F_v}$ be the ring of integers of $F_v$, and let $\mathcal O_{E_v}$ be the ring of integers of $E_v$ (the product of the two rings of integers at a split place). Write $\eta=\eta_{E/F}$ for the quadratic character associated with $E/F$ and $\eta_v$ for its local component. Write $|\cdot|_{E_v}$ for the normalized absolute value (the product of the normalized absolute values at a split place).

For a decomposable adelic object $g$, write $g_\infty$ and $g_{\mathrm f}$ for its archimedean and finite components, respectively, and $g_v$ for its component at $v$.

Let $\psi_\Q$ be the standard additive character of $\A_\Q/\Q$ with real component $t\mapsto e^{2\pi it}$. Put $\psi_F=\psi_\Q\circ\Tr_{F/\Q}$. Write $\psi_{F,v}$ for the local component of $\psi_F$.

For a positive integer $m$, write $1_m$ for the identity matrix of size $m$. Choose a basis $e_1,\ldots,e_{2r}$ of $W$ in which the skew-Hermitian form has matrix
\[
 \begin{pmatrix}0&1_r\\-1_r&0\end{pmatrix}.
\]
We use row coordinates for $W$, with $G$ acting on the right. Let $P=MN$ be the Siegel parabolic stabilizing the span of $e_{r+1},\ldots,e_{2r}$. Its Levi and unipotent elements are
\[
 m(a)=\begin{pmatrix}a&0\\0&(a^*)^{-1}\end{pmatrix},\qquad
 n(b)=\begin{pmatrix}1_r&b\\0&1_r\end{pmatrix},
 \quad a\in\mathrm{GL}_r(E),\quad b\in\Herm_r(F),
\]
where $a^*={}^t\bar a$ and $\Herm_m(F)=\{b\in\mathrm{Mat}_m(E):b^*=b\}$. The same notation is used over local fields and adeles. Let $V$ be a Hermitian space with form conjugate-linear in the first variable and linear in the second. For $x=(x_1,\ldots,x_m)\in V^m$, define the moment matrix by
\[
 T(x)=\bigl((x_i,x_j)_V\bigr)_{i,j}.
\]
It satisfies $T(xa)=a^*T(x)a$. Write $\Herm_m^\circ(F)$ for the nonsingular matrices and $T>0$ for total positive definiteness. For $T\in\Herm_m(F)$ or $\Herm_m(\A_F)$, write $T_v$ for its component at $v$. For $T,b\in\Herm_m(F_v)$ put $\psi_{T,v}(b)=\psi_{F,v}(\tr(Tb))$. For $T\in\Herm_m(F)$ and $b\in\Herm_m(\A_F)$ put $\psi_T(b)=\psi_F(\tr(Tb))$.

Let $W^\Box=W\oplus W^-$, where $W^-$ is $W$ with the opposite skew-Hermitian form. Let $e'_j$ denote the copy of $e_j$ in $W^-$. The doubling embedding is $\iota:G\times G\hookrightarrow G^\Box=U(W^\Box)$, acting on the two summands. Use the ordered basis
\[
 (e_1,\ldots,e_r,-e'_1,\ldots,-e'_r,
 e_{r+1},\ldots,e_{2r},e'_{r+1},\ldots,e'_{2r})
\]
of $W^\Box$, as in \cite[\S3]{LL}. Its skew-Hermitian form has matrix $w_n=\begin{psmallmatrix}0&1_n\\-1_n&0\end{psmallmatrix}$. Write $P^\Box$ for the Siegel parabolic stabilizing the span of the last $n$ basis vectors and $N^\Box$ for its unipotent radical. The Levi and unipotent elements have the same matrix expressions as those of $P$, with $r$ replaced by $n$. Put
\[
 \mathbf w=\begin{pmatrix}0&0&1_r&0\\0&1_r&0&0\\-1_r&1_r&0&0\\0&0&1_r&1_r\end{pmatrix}\in G^\Box(F).
\]
Then $P^\Box\mathbf w\iota(G\times G)$ is Zariski open in $G^\Box$ (\cite[\S3]{LL}).

Let $\delta^\Box:P^\Box\to\operatorname{Res}_{E/F}\mathbb G_m$ be the determinant on the Siegel Levi.

For $m=r,n$ and a finite place $v$, let $K_{m,v}$ be the stabilizer of $\mathcal O_{E_v}^{2m}$. At a real place $u$, let $K_{m,u}$ be the stabilizer of $i1_m$ in the Hermitian symmetric domain (\cite[Notation~2.3(G5)]{LL}).
Normalize the Haar measure $dg_v$ on $G(F_v)$ at a finite place by $\vol(K_{r,v})=1$. At a real place $u$, equip $K_{r,u}$ with its probability Haar measure and $G(F_u)/K_{r,u}$ with the invariant measure
\[
 \frac{dz}{\det(1_r-z^*z)^{2r}}
\]
in the bounded realization $\{z\in M_r(\C):1_r-z^*z>0\}$, where $dz$ is the product of the usual Lebesgue measures on the complex entries of $z$ (\cite[\S1]{Garrett}). These determine the Haar measure $dg_u$ on $G(F_u)$. In the coordinates $\tau=X+iY$ of the Hermitian upper half-space, the Cayley transformation $z=(\tau-i1_r)(\tau+i1_r)^{-1}$ gives the measure
\[
 2^{-r(r+1)}(\det Y)^{-2r}\,dX\,dY,
\]
where $dX$ and $dY$ are the products of the Lebesgue measures in the diagonal entries and the real and imaginary parts of the entries above the diagonal of the Hermitian matrices.

\subsection{Local doubling integrals}\label{sec:local}
In this and the next subsection, fix a place $v$ of $F$, a Hermitian space $V_v$ of dimension $n$ over $E_v$, an irreducible unitarizable representation $\pi_v$ of $G(F_v)$ and a nonzero $K_{r,v}$-finite vector $f_v\in\pi_v$. We study the convergence of the local doubling integrals and the choices of Schwartz functions.

\paragraph{Local Siegel--Weil sections.}
For a local or adelic vector space $U$, write $\mathcal S(U)$ for its Schwartz space. Write $\omega_v$ and $\omega_v^\Box$ for the Weil representations of $G(F_v)\times U(V_v)$ and $G^\Box(F_v)\times U(V_v)$ on $\mathcal S(V_v^r)$ and $\mathcal S(V_v^n)$, respectively, with additive character $\psi_{F,v}$ and trivial splitting characters. Use the Fourier transform and Weil constant $\gamma_{V_v,\psi_{F,v}}$ of \cite[Notation~2.4(W1)]{LL}. For $\omega=\omega_v$ or $\omega_v^\Box$, the formulas on the Siegel parabolic are
\[
 \omega(m(a))\phi(x)=|\det a|_{E_v}^{r}\phi(xa),\qquad
 \omega(n(b))\phi(x)=\psi_{T(x),v}(b)\phi(x).
\]
The action of $h\in U(V_v)$ is given by $\phi(x)\mapsto\phi(h^{-1}x)$.

For $\Phi_v\in\mathcal S(V_v^n)$ and $g\in G^\Box(F_v)$, the local Siegel--Weil section at zero is
\[
 f_{\Phi_v}^{(0)}(g)=(\omega_v^\Box(g)\Phi_v)(0).
\]
Its flat extension $f_{\Phi_v}^{(s)}$ is a section of the normalized induced representation
\[
 \operatorname{Ind}_{P^\Box(F_v)}^{G^\Box(F_v)}(|\delta^\Box|_{E_v}^{s}),
\]
with restriction to $K_{n,v}$ independent of $s$.

\paragraph{The local doubling integral.}
Equip $\pi_v$ with a $G(F_v)$-invariant Hermitian inner product $\langle\ ,\ \rangle_v$, unique up to a positive real scalar. For $g\in G(F_v)$ put
\[
 m_v(g)=\overline{\frac{\langle\pi_v(g)f_v,f_v\rangle_v}{\langle f_v,f_v\rangle_v}}.
\]
Put
\[
 Z_v(s)=\int_{G(F_v)}m_v(g)\,f_{\Phi_v}^{(s)}(\mathbf w\iota(g,1))\,dg_v.
\]
We suppress the dependence of $Z_v(s)$ on $f_v$ and $\Phi_v$.

For $g\in G(F_v)$, choose an Iwasawa decomposition
\[
 \mathbf w\iota(g,1)=p(g)k(g),
\]
where $p(g)\in P^\Box(F_v)$ and $k(g)\in K_{n,v}$. Set
\[
 H(g)=|\delta^\Box(p(g))|_{E_v}.
\]
This is independent of the Iwasawa decomposition.

\begin{lemma}\label[lemma]{lem:cartanH}
At a nonsplit place, take Cartan representatives $a=m(\operatorname{diag}(a_1,\ldots,a_r))$ with $t_i=|a_i|_{E_v}$ and $t_1\ge\cdots\ge t_r\ge1$. Then
\[
 H(a)\asymp\prod_{i=1}^r t_i^{-1}.
\]
At a split place, identify $G(F_v)$ with $\mathrm{GL}_n(F_v)$ and take diagonal Cartan representatives $a=\operatorname{diag}(a_1,\ldots,a_n)$. Then
\[
 H(a)\asymp\prod_{i=1}^n\max(|a_i|,|a_i|^{-1})^{-1}.
\]
Both estimates hold uniformly on $K_{r,v}aK_{r,v}$. If $v$ is finite, then for every $j\in\mathbb Z$ the set
\[
 \{g\in G(F_v):H(g)=q_v^{-j}\}
\]
is compact.
\end{lemma}
\begin{proof}
The estimates, including their uniformity on Cartan double cosets, follow by essentially the same calculation as in \cite[Lemma~3.1, (31)]{PSS}, applied to the unitary doubling embedding. At a finite place, the estimates imply that each level set of $H$ is contained in finitely many Cartan double cosets. Since $H$ is continuous, the level set is compact.
\end{proof}

\begin{corollary}\label[corollary]{cor:section-integrable}
For $\operatorname{Re}s$ sufficiently large, the function
\[
 g\longmapsto f_{\Phi_v}^{(s)}(\mathbf w\iota(g,1))
\]
is integrable on $G(F_v)$. At a finite place where $E_v$ is split or unramified over $F_v$, if $f_{\Phi_v}^{(s)}$ is spherical and takes value $1$ at the identity, then
\[
 \int_{G(F_v)}|f_{\Phi_v}^{(s)}(\mathbf w\iota(g,1))|\,dg_v
 =1+O(q_v^{-2})
\]
for $\operatorname{Re}s$ sufficiently large, with a bound uniform in $v$.
\end{corollary}
\begin{proof}
The first assertion follows by the same Cartan decomposition argument as in \cite[Lemma~3.1]{PSS}. In the spherical case, taking the absolute value of the section amounts to replacing $s$ by $\operatorname{Re}s$. The second assertion follows from the unramified doubling integral formula \cite[Theorem~3.1]{JSLi} (see also \cite[\S2C]{LiuI}), applied to the trivial representation: for $\operatorname{Re}s$ sufficiently large, each of its finitely many Euler factors, or their inverses, is $1+O(q_v^{-2})$ uniformly in $v$.
\end{proof}

\begin{lemma}\label[lemma]{lem:localreg}
Suppose that $\pi_v$ is tempered and the flat section $f_{\Phi_v}^{(s)}$ is $K_{n,v}$-finite. Then $Z_v(s)$ converges absolutely, locally uniformly for $\operatorname{Re}s>-1/2$.
\end{lemma}
\begin{proof}
Absolute convergence follows from \cite[Lemma~7.2]{Yamana}. Let $C$ be a compact subset of the half-plane $\operatorname{Re}s>-1/2$. Choose $\sigma\in\R$ such that $-1/2<\sigma<\operatorname{Re}s$ for every $s\in C$. By flatness, the absolute value of the section at $s$ is its absolute value at $\sigma$ multiplied by $H(g)^{\operatorname{Re}s-\sigma}$, which is uniformly bounded by \Cref{lem:cartanH}.
\end{proof}

\paragraph{Local theta dichotomy.}
The local theta lift of $\pi_v$ to $U(V_v)$ with respect to $\omega_v$ is nonzero if and only if
\[
 \operatorname{Hom}_{G(F_v)}(\mathcal S(V_v^r),\pi_v)\ne0,
\]
where $\mathcal S(V_v^r)$ carries the action of $\omega_v$.

\begin{lemma}[Local theta dichotomy]\label[lemma]{lem:thetadichotomy}
At a nonsplit finite place $v$, for an irreducible admissible representation $\pi_v$ of $G(F_v)$ there is a unique Hermitian space $V_v$ of dimension $n$ over $E_v$, up to isomorphism, to which the local theta lift of $\pi_v$ is nonzero.
\end{lemma}
\begin{proof}
This follows from the conservation relation of Sun--Zhu \cite[Theorem~1.10]{SunZhu} and persistence in the two Witt towers of even-dimensional Hermitian spaces.
\end{proof}

\paragraph{Nonvanishing at finite places.}
For a finite place $v$, put
\[
 (V_v^m)_{\mathrm{reg}}=\{x\in V_v^m:\det T(x)\ne0\}.
\]

\begin{lemma}\label[lemma]{lem:localnonvan}
Suppose $v$ is finite and $\pi_v$ is tempered. Take $V_v$ to be the Hermitian space given by \Cref{lem:thetadichotomy} at a nonsplit place, and the unique Hermitian space of dimension $n$ at a split place. For any nonzero $f_v\in\pi_v$, there exist $\Q$-valued $\phi_{1,v},\phi_{2,v}\in\mathcal S(V_v^r)$ such that, for $\Phi_v=\phi_{1,v}\otimes\bar\phi_{2,v}$,
\[
 Z_v(0)\ne0,\qquad \supp(\Phi_v)\subset(V_v^n)_{\mathrm{reg}}.
\]
\end{lemma}
\begin{proof}
At a nonsplit place, by \cite[Proposition~2.6.1]{MeslandSengun}, $Z_v(0)\ne0$ for some choice of $f_v$ and $\Phi_v\in\mathcal S(V_v^n)$. For the other Hermitian space of dimension $n$, $Z_v(0)=0$ for all choices of vectors and Schwartz functions by \Cref{lem:thetadichotomy} and the seesaw identity in the proof of \cite[Proposition~3.6]{LL}. At a split place, the nonvanishing for some choice follows from \cite[Proposition~3.6(2)]{LL}.

By \cite[Proposition~3.13 and its proof]{LL}, for the given nonzero $f_v$ there exist $\phi_{1,v},\phi_{2,v}\in\mathcal S(V_v^r)$ such that
\[
 Z_v(0)\ne0,\qquad \supp(\phi_{1,v}\otimes\bar\phi_{2,v})\subset(V_v^n)_{\mathrm{reg}}.
\]
The proof of that proposition is local and applies with the nonvanishing and vanishing just established. Writing the Schwartz functions as linear combinations of characteristic functions of compact open subsets of their supports, we may assume by sesquilinearity that both are characteristic functions.
\end{proof}

\subsection{Algebraicity of local integrals}\label{sec:localarith}
At finite places, we prove the algebraicity of $Z_v(0)$ and the values of the local Whittaker integrals at $s=0$. We also show that the derivatives of the latter at $s=0$ are algebraic multiples of $\log q_v$.

Let $v$ be a finite place and put $X=q_v^{-s}$. The local Weil representation preserves $\overline{\Q}$-valued Schwartz functions, since its formulas use finite Fourier sums, Weil indices and algebraic Haar volumes. Thus, if $\Phi_v$ is $\overline{\Q}$-valued, the restriction of $f_{\Phi_v}^{(s)}$ to $K_{n,v}$ is algebraic-valued and independent of $s$. By normalized induction,
\[
 f_{\Phi_v}^{(s)}(g)\in\overline{\Q}[X,X^{-1}]
 \qquad(g\in G^\Box(F_v)).
\]

\paragraph{Local doubling integrals.}
\begin{lemma}\label[lemma]{lem:localdoublingalg}
Suppose $v$ is finite, $\pi_v$ is tempered and both $m_v$ and $\Phi_v$ take values in $\overline{\Q}$. Then $Z_v(0)\in\overline{\Q}$.
\end{lemma}
\begin{proof}
By \cite[\S2C]{LiuI}, $Z_v(s)$ is a rational function of $X$. By \Cref{lem:cartanH}, each level set $\{g:H(g)=q_v^{-j}\}$, $j\in\mathbb Z$, is compact, and $H$ is bounded above. By flatness, integration over these level sets gives a Laurent expansion of $Z_v(s)$ for $\operatorname{Re}s$ sufficiently large. Its coefficients are algebraic by the preceding observation, the local constancy of the integrands, and the rationality of Haar volumes of compact open subsets. Thus
\[
 Z_v(s)\in\C(X)\cap\overline{\Q}((X))=\overline{\Q}(X).
\]
By \Cref{lem:localreg}, it is regular at $s=0$.
\end{proof}

\paragraph{Local Whittaker integrals.}
For $T\in\Herm_n^\circ(F_v)$ and $g\in G^\Box(F_v)$ define the local Whittaker integral
\[
 W_{T,v}(s,g,\Phi_v)=\int_{\Herm_n(F_v)}
 f_{\Phi_v}^{(s)}(w_n n(b)g)\psi_{T,v}(b)^{-1}\,db,
\]
where $db$ is self-dual for the trace pairing and $\psi_{F,v}$. The integral is defined by meromorphic continuation and is entire for nonsingular $T$, by the proof of \Cref{lem:localalg} at finite places and by \cite[Lemma~2.8(1)]{LiuI} at archimedean places. A prime on a Whittaker function or an Eisenstein series denotes differentiation in $s$.
\begin{lemma}\label[lemma]{lem:localalg}
At a finite place, if $\Phi_v$ takes values in $\overline{\Q}$ and $T$ is nonsingular, then
\[
 W_{T,v}(s,g,\Phi_v)\in \overline{\Q}[q_v^{-s},q_v^s],\qquad
 W'_{T,v}(0,g,\Phi_v)\in \overline{\Q}\log q_v.
\]
In particular $W_{T,v}(0,g,\Phi_v)\in \overline{\Q}$.
\end{lemma}

\begin{proof}
Write $F_s(b)=f_{\Phi_v}^{(s)}(w_n n(b)g)$. By flatness, a compact open subgroup $K'\subset K_{n,v}$, independent of $s$, fixes the section on the right. Choose a compact open subgroup $A\subset\mathrm{GL}_n(\mathcal O_{E_v})$ such that $g^{-1}m(a)g\in K'$ for $a\in A$. Since $n(aba^*)=m(a)n(b)m(a)^{-1}$, $w_nm(a)=m((a^*)^{-1})w_n$ and $|\det a|_{E_v}=1$, we have $F_s(aba^*)=F_s(b)$.

For $\operatorname{Re}s$ sufficiently large, the integral converges absolutely, and the change of variables $b\mapsto aba^*$, with Jacobian $|\det a|_{E_v}^n=1$, gives
\[
 W_{a^*Ta,v}(s,g,\Phi_v)=W_{T,v}(s,g,\Phi_v)
 \qquad(a\in A).
\]
Since $T$ is nonsingular, the differential $x\mapsto x^*T+Tx$ of $a\mapsto a^*Ta$ at $1_n$ is onto $\Herm_n(F_v)$ (take $x=\frac12T^{-1}h$ for $h\in\Herm_n(F_v)$). Thus $\{a^*Ta-T:a\in A\}$ contains a compact open additive subgroup $U$ of $\Herm_n(F_v)$. Averaging over $U$ with its probability Haar measure gives
\[
 W_{T,v}(s,g,\Phi_v)=\int_{U^\perp}F_s(b)\psi_{T,v}(b)^{-1}\,db,
\]
where $U^\perp$ is the compact open annihilator of $U$ for the trace pairing with respect to $\psi_{F,v}$.

By right $K'$-invariance, $F_s$ is constant on cosets of a lattice independent of $s$. By the observation at the beginning of this subsection, its values belong to $\overline{\Q}[X,X^{-1}]$. Since the Haar volumes of compact open subsets and the character values are algebraic, the last integral gives $W_{T,v}(s,g,\Phi_v)=R(X)$ with $R\in\overline{\Q}[X,X^{-1}]$ for $\operatorname{Re}s$ sufficiently large, and hence for all $s$. Finally $W'_{T,v}(0,g,\Phi_v)=-R'(1)\log q_v$.
\end{proof}

\subsection{Choice of global data}\label{sec:globaldata}
Fix an irreducible cuspidal automorphic representation $\pi=\bigotimes_v\pi_v$ of $G(\A_F)$ satisfying \Cref{ass:pi}. Put $\Pi=\BC(\pi)$ and $\pi_{\mathrm f}=\bigotimes_{v\nmid\infty}\pi_v$.

\paragraph{Modular forms.}
Choose a sufficiently small compact open subgroup $K=\prod_{v\nmid\infty}K_v\subset G(\A_{F,\mathrm f})$ such that $\pi_{\mathrm f}^K\ne0$. For each real place $u$, let $\kappa_{r,u}^r$ be the scalar weight character of $K_{r,u}$ in \cite[Notation~2.3(G6)]{LL}, which gives the lowest $K_{r,u}$-type of $\pi_u$ (\cite[Remark~1.4(1)]{LL}). Put
\[
 K_\infty=\prod_{u\mid\infty}K_{r,u},\qquad
 \kappa_r^r=\prod_{u\mid\infty}\kappa_{r,u}^r.
\]
Let $M(K)$ be the space of holomorphic automorphic forms on $G(\A_F)$ satisfying
\[
 b(gkk_\infty)=\kappa_r^r(k_\infty)b(g)
\]
for $k\in K$ and $k_\infty\in K_\infty$. Let $S(K)\subset M(K)$ be the subspace of cuspidal forms.
We also write $\pi$ for its realization in the space of cuspidal automorphic forms.
Let
\[
 \mathfrak H=G(F_\infty)/K_\infty
 =\prod_{u\mid\infty}G(F_u)/K_{r,u}
\]
be the Hermitian symmetric domain. We use the classical coordinates on $\mathfrak H$ given by representatives
\begin{equation}\label{eq:classical-coordinates}
 g_\infty=n(X)m(a),\qquad Y=aa^*>0,\qquad \tau=X+iY.
\end{equation}
For a function $b$ on $G(\A_F)$ transforming under right translation by $K_\infty$ according to $\kappa_r^r$ or its complex conjugate, and for $g_{\mathrm f}\in G(\A_{F,\mathrm f})$, define the associated classical function $b_{g_{\mathrm f}}\colon\mathfrak H\to\C$ by
\[
 b_{g_{\mathrm f}}(\tau)=\left(\prod_{u\mid\infty}(\det Y_u)^{-n/2}\right)b(g_\infty,g_{\mathrm f}).
\]
This is independent of the choice of $a$ with $aa^*=Y$, since both weight characters are trivial on $K_{r,u}\cap M(F_u)$ for each $u$.
For functions in two adelic variables, we use the same convention in each variable.
Put
\[
 \Gamma_{g_{\mathrm f}}=G(F)\cap g_{\mathrm f}Kg_{\mathrm f}^{-1}.
\]
For $b\in M(K)$, the associated classical function is a holomorphic modular form on $\mathfrak H$ for $\Gamma_{g_{\mathrm f}}$ of weight given by $\kappa_r^r$. It represents a section of the corresponding automorphic line bundle on $\Gamma_{g_{\mathrm f}}\backslash\mathfrak H$, rather than a scalar-valued function on this quotient.
For $T\in\Herm_r(F)$ put
\[
 q^T(\tau)=\exp\bigl(2\pi i\sum_{u\mid\infty}\tr(T_u\tau_u)\bigr).
\]
Put
\[
 [G]=G(F)\backslash G(\A_F),
\]
with the quotient measure $dg$ induced by $\prod_v dg_v$. For $a,b\in M(K)$ with at least one of them in $S(K)$, put
\[
 \langle a,b\rangle_{\pet}=\int_{[G]}a(g)\overline{b(g)}\,dg.
\]

\paragraph{Algebraic structures on modular forms.}
Choose representatives $g_{\mathrm f}$ of $G(F)\backslash G(\A_{F,\mathrm f})/K$. Let $M(K)_{\overline{\Q}}$ consist of $b\in M(K)$ such that, for each representative $g_{\mathrm f}$, the Fourier coefficients of $b_{g_{\mathrm f}}(\tau)$ at the cusp defined by $P$ belong to $\overline{\Q}$. Put $S(K)_{\overline{\Q}}=M(K)_{\overline{\Q}}\cap S(K)$.

The arithmetic quotients $\Gamma_{g_{\mathrm f}}\backslash\mathfrak H$ have complex dimension $D=dr^2$. Choose a $\Q$-basis of $\Herm_r(F)$ and let $t_1,\ldots,t_D$ be the corresponding complex linear coordinates on the complexification of $\Herm_r(F_\infty)$. For $a\in M(K)$ put
\[
 \omega_{a,g_{\mathrm f}}=(2\pi i)^D a_{g_{\mathrm f}}(\tau)\,dt_1\wedge\cdots\wedge dt_D.
\]
\Needspace{5\baselineskip}
\begin{proposition}\label[proposition]{prop:algebraicforms}
For every sufficiently small level $K$ the following hold.
\begin{enumerate}[label=(\roman*)]
 \item The arithmetic quotients above have models over $\overline{\Q}$ as connected components of a PEL Shimura variety. Their Hecke correspondences and the maps induced by inclusion of levels are defined over $\overline{\Q}$ for compatible models.
 \item On smooth toroidal compactifications of these quotients, the map $a\mapsto(\omega_{a,g_{\mathrm f}})_{g_{\mathrm f}}$ identifies $M(K)_{\overline{\Q}}$ and $S(K)_{\overline{\Q}}$ with the spaces of logarithmic and regular top differential forms over $\overline{\Q}$, respectively.
 \item $M(K)_{\overline{\Q}}$ and $S(K)_{\overline{\Q}}$ are $\overline{\Q}$-structures independent of the choice of representatives $g_{\mathrm f}$, stable under the level-$K$ Hecke algebra over $\overline{\Q}$ (with rational Haar normalization) and compatible with pullback to smaller levels.
\end{enumerate}
\end{proposition}
\begin{proof}
Let $\widetilde G$ be the unitary similitude group over $\Q$ with rational multiplier associated with $W$. Since $K$ is sufficiently small, it is contained in a neat compact open subgroup of $\widetilde G(\A_{\Q,\mathrm f})$ with unit multipliers at every finite place. Multiplying $K$ by a sufficiently small normal open subgroup of this subgroup gives a compact open subgroup $\widetilde K$ such that
\[
 \widetilde K\cap G(\A_{F,\mathrm f})=K.
\]
The positive rational multipliers in the arithmetic subgroups of $\widetilde G$ at representatives $g_{\mathrm f}\in G(\A_{F,\mathrm f})$ are units at every finite place, hence equal to one. Thus the above arithmetic quotients are connected components of the PEL Shimura variety at level $\widetilde K$. They are distinct for distinct double cosets: a rational similitude identifying two such components has positive multiplier, which is a finite unit, and therefore lies in $G(F)$. These components are defined over $\overline{\Q}$. The correspondences induced by $G(\A_{F,\mathrm f})$ and the maps for smaller levels are restrictions of the algebraic Hecke correspondences and level maps for $\widetilde G$, using sufficiently small compatible similitude levels. This proves (i).

Under the identification $K_{r,u}\simeq U(r)\times U(r)$ of \cite[Notation~2.3(G5)--(G6)]{LL}, the determinant of the holomorphic tangent representation has character $(\det k_1/\det k_2)^r=\kappa_{r,u}^r$. By the extended Kodaira--Spencer isomorphism \cite[Theorem~6.4.1.1(4)]{Lan}, modular forms of this weight correspond to logarithmic top differential forms on smooth toroidal compactifications, and cusp forms to regular top differential forms. Lan's comparison \cite[Theorem~5.3.5 and Remark~5.3.6]{LanComparison} identifies the analytic and algebraic $q$-expansions at maximal isotropic cusps. For a lattice basis $\lambda_1,\ldots,\lambda_D$ of characters of the cusp torus over $\overline{\Q}$,
\[
 \bigwedge_{j=1}^D d\log q^{\lambda_j}
   =(2\pi i)^D c_0\,dt_1\wedge\cdots\wedge dt_D,\qquad c_0\in\overline{\Q}^\times,
\]
where $c_0$ is the determinant of the lattice basis in the rational coordinates $t_j$ (using the trace pairing). Changes of algebraic torus trivialization affect the coefficients only by algebraic scalars. Hence the algebraic $q$-expansion of $\omega_{a,g_{\mathrm f}}$ has algebraic coefficients if and only if the classical Fourier coefficients of $a_{g_{\mathrm f}}$ are algebraic. A full $q$-expansion at such a cusp determines a modular form on the corresponding connected component. The $q$-expansion principle \cite[Proposition~7.1.2.15]{Lan} gives (ii).

Since the comparison applies at every maximal isotropic cusp, (ii) gives the asserted $\overline{\Q}$-structures and independence of representatives. By (i), Hecke operators act on the algebraic forms by pullback and trace, with rational coefficients from the Haar normalization. For smaller levels the corresponding forms pull back to algebraic forms, using compatible toroidal compactifications or a common refinement. This proves (iii).
\end{proof}

\Needspace{5\baselineskip}
\paragraph{Choice of the cusp form.}
\begin{lemma}\label[lemma]{lem:algebraicf}
There is a realization of $\pi$ in the space of cuspidal automorphic forms and a nonzero factorizable cusp form
\[
 f=\bigotimes_v f_v\in\pi\cap S(K)_{\overline{\Q}}
\]
for which the normalized local matrix coefficients $m_v$ take values in $\overline{\Q}$ at every finite place. Moreover, $\pi\cap S(K)_{\overline{\Q}}$ is a $\overline{\Q}$-structure on $\pi\cap S(K)$, and
\[
 \frac{\langle a,b\rangle_{\pet}}{\|f\|_{\pet}^2}\in\overline{\Q}
 \qquad(a,b\in\pi\cap S(K)_{\overline{\Q}}).
\]
The latter assertions remain true with $K$ replaced by any compact open subgroup $K'\subseteq K$.
\end{lemma}
\begin{proof}
By \Cref{prop:algebraicforms}(iii), the level-$K$ Hecke algebra acts on $S(K)_{\overline{\Q}}$, and its image is semisimple since its complexification is stable under the Petersson adjoint. Hence $S(K)$ contains a simple Hecke submodule isomorphic to $\pi_{\mathrm f}^K$ and defined over $\overline{\Q}$. We realize $\pi$ as the cuspidal representation it generates and choose a nonzero factorizable cusp form $f\in\pi\cap S(K)_{\overline{\Q}}$ (cf. \cite[\S4.1.3]{HarrisAdjoint}).

For $K'\subseteq K$, the level-$K'$ Hecke translates of $f$ span $\pi\cap S(K')$ and are algebraic. Thus we may choose a basis $e_1=f,e_2,\ldots,e_m$ of $\pi\cap S(K')_{\overline{\Q}}$. Let $A$ be the matrix of the normalized Petersson pairing in this basis, with entries $A_{ij}=\langle e_j,e_i\rangle_{\pet}/\|f\|_{\pet}^2$. We show that $A$ is uniquely determined by a system of linear equations over $\overline{\Q}$.

For $h$ in the level-$K'$ Hecke algebra over $\overline{\Q}$, the adjointness relation
\[
 \langle ha,b\rangle_{\pet}=\langle a,h^*b\rangle_{\pet},
\]
where $h^*(g)=\overline{h(g^{-1})}$, gives the matrix equation
\begin{equation}\label{eq:hecke-petersson}
 AM_h=M_{h^*}^{\dagger}A,
\end{equation}
where $M_h$ is the matrix of $h$ in the chosen basis and $\dagger$ denotes conjugate transpose. Since $M_h$ and $M_{h^*}$ have algebraic entries, these are linear equations over $\overline{\Q}$ in the entries of $A$.

If $A'$ is another solution of \Cref{eq:hecke-petersson} for all $h$, then, since $A$ is invertible,
\[
 (A^{-1}A')M_h=M_h(A^{-1}A').
\]
Since $\pi\cap S(K')$ is a simple Hecke module, Schur's lemma implies that $A^{-1}A'$ is a scalar matrix. Thus \Cref{eq:hecke-petersson} determines $A$ up to a scalar. Adding the normalization $A_{11}=1$ gives a linear system over $\overline{\Q}$ with a unique solution. Consequently, $A$ has algebraic entries.

Let $v$ be a finite place and regard $g\in G(F_v)$ as an element of $G(\A_F)$. By \Cref{prop:algebraicforms}(iii), the right translate $f(\cdot g)$ is algebraic at a sufficiently small level. Hence, by factorization,
\begin{equation}\label{eq:matrixalg}
 m_v(g)=\frac{\overline{\langle f(\cdot g),f\rangle_{\pet}}}{\|f\|_{\pet}^2}\in\overline{\Q}.
\end{equation}
\end{proof}
Fix the realization of $\pi$ and the cusp form $f$ given by \Cref{lem:algebraicf}.
\begin{corollary}\label[corollary]{cor:heckealg}
At a finite place $v$ where $\pi_v$ is unramified and $K_v=K_{r,v}$ is hyperspecial, the eigenvalues of the spherical Hecke algebra on $\pi_v$ belong to $\overline{\Q}$.
\end{corollary}
\begin{proof}
The spherical Hecke operators at $v$ preserve $S(K)_{\overline{\Q}}$ and act on the one-dimensional space $\pi_v^{K_v}$ by scalars, which are therefore algebraic.
\end{proof}

\paragraph{The Hermitian space associated with $\pi$.}
At each nonsplit finite place take $V_v$ to be the Hermitian space given by \Cref{lem:thetadichotomy}. At split places take the unique Hermitian space of dimension $n$ over $E_v$, and at each real place take the positive definite space of dimension $n$, to which $\pi_u$ has nonzero local theta lift (\cite[Remark~1.4(1)]{LL}). At almost all finite places $v$, $E/F$ is unramified and $V_v$ has a self-dual $\mathcal O_{E_v}$-lattice. Fix such lattices $\Lambda_v\subset V_v$ at these places. Let $V$ be the Hermitian space over $\A_E$ obtained as the restricted product of the local spaces with respect to these lattices, and let $V_{\mathrm f}$ be its finite part. The local epsilon criterion for theta correspondence \cite[Theorem~4.1(i)--(ii)]{GI} identifies the product of the local Hermitian invariants of $V_v$ with the global root number of $\Pi$. Since that root number is $-1$, $V$ is incoherent, that is, it is not the adelization of a Hermitian space over $E$.

Write $\omega=\bigotimes_v\omega_v$ and $\omega^\Box=\bigotimes_v\omega_v^\Box$ for the adelic Weil representations attached to $V$, and $\omega_{\mathrm f}=\bigotimes_{v\nmid\infty}\omega_v$ for the finite part of $\omega$.

\paragraph{Conditions on the Schwartz functions.}

Choose two distinct split finite places $v_1,v_2$ at which $\pi_v$ is unramified, $f_v$ is $K_{r,v}$-fixed, $\psi_{F,v}$ has conductor $\mathcal O_{F_v}$, and $\Lambda_v$ is defined. For $\phi_{i,v}\in\mathcal S(V_v^r)$ put $\Phi_v=\phi_{1,v}\otimes\bar\phi_{2,v}$ at finite places. We require the following condition on the support of the finite Schwartz functions:
\begin{equation}\label{eq:reg}
 \supp(\phi_{1,v_j}\otimes\bar\phi_{2,v_j})
 \subset (V_{v_j}^{n})_{\mathrm{reg}},\quad j=1,2.
\end{equation}
The support condition will be used to ensure the vanishing of singular Fourier coefficients of the differentiated Eisenstein series and the disjointness of the special cycles in \Cref{sec:data}.

\begin{lemma}\label[lemma]{lem:schwartz}
After possibly shrinking $K$ at finitely many places, there exist factorizable Schwartz functions $\phi_i=\bigotimes_{v\nmid\infty}\phi_{i,v}\in\mathcal S(V_{\mathrm f}^r)$, $i=1,2$, with the following properties:
\begin{enumerate}[label=(\roman*)]
 \item The functions $\phi_{i,v}$ take values in $\overline{\Q}$ and are equal to $\mathbf 1_{\Lambda_v^r}$ at almost all finite places.
 \item The support condition \Cref{eq:reg} holds.
 \item For $\Phi_v=\phi_{1,v}\otimes\bar\phi_{2,v}$, one has $Z_v(0)\ne0$ at every finite place.
 \item The functions $\phi_i$ are $K$-invariant, and the local flat sections $f_{\Phi_v}^{(s)}$ are right $\iota(K_v\times K_v)$-invariant for all finite $v$ and all $s$.
\end{enumerate}
\end{lemma}
\begin{proof}
By \Cref{lem:localnonvan} and the unramified doubling formula, there exist $\overline{\Q}$-valued factorizable functions on $V_{\mathrm f}^r$ satisfying \Cref{eq:reg}, with local components $\mathbf 1_{\Lambda_v^r}$ at almost all finite places and $Z_v(0)\ne0$ at every finite place. For such a pair, shrink $K$ at finitely many places, if necessary, so that the functions are $K$-invariant and their local flat sections are right $\iota(K_v\times K_v)$-invariant for all $s$. We still denote the smaller level by $K$. By \Cref{prop:algebraicforms}(iii), the same cusp form $f$ is algebraic at this level. The normalized local matrix coefficients are unchanged.
\end{proof}

Fix a pair $\phi_1,\phi_2$ as in \Cref{lem:schwartz} and put
\[
 \Phi_{\mathrm f}=\phi_1\otimes\overline{\phi_2}
 =\bigotimes_{v\nmid\infty}\Phi_v.
\]
At each real place take $\Phi_u=\Phi_u^0$, where $\Phi_u^0(x)=e^{-2\pi\tr T(x)}$ on $V_u^n$. Put
\[
 \Phi=\Phi_{\mathrm f}\otimes\bigotimes_{u\mid\infty}\Phi_u^0,
 \qquad f_\Phi^{(s)}=\bigotimes_v f_{\Phi_v}^{(s)}.
\]

\paragraph{Representatives of the double cosets.}
By weak approximation for unitary groups (\cite[\S7.1, p.~402]{PlatonovRapinchuk}), choose a finite set
\[
 \mathcal C\subset G(\A_{F,\mathrm f})
\]
of representatives of $G(F)\backslash G(\A_{F,\mathrm f})/K$ such that $c_{v_1}=c_{v_2}=1$ for every $c\in\mathcal C$.

Let $S$ be a finite set of places of $F$ containing the archimedean places and $v_1,v_2$, such that for every $v\notin S$:
\begin{enumerate}[label=(\roman*)]
 \item $E/F$ and $\pi$ are unramified;
 \item $K_v=K_{r,v}$ is hyperspecial and $f_v$ is $K_v$-fixed;
 \item $\Lambda_v$ is defined and self-dual, and $\phi_{i,v}=\mathbf 1_{\Lambda_v^r}$ for $i=1,2$;
 \item $\psi_{F,v}$ has conductor $\mathcal O_{F_v}$.
\end{enumerate}
Euler products with superscript $S$ omit these places. We retain this pair of Schwartz functions and this set $S$ until the Hecke modification in \Cref{sec:homtriv}, where the pair is modified and $S$ is enlarged as needed. The results below use only the four properties of the pair in \Cref{lem:schwartz} and the stated conditions on $S$.

\subsection{The global doubling formula}\label{sec:globaldoubling}
We first use the doubling formula to express a cuspidal pairing of the differentiated Siegel Eisenstein series in terms of $L'(1/2,\Pi)$, and determine the proportionality factor up to a nonzero algebraic number. We then consider the doubling integral with only the second variable integrated.

The (unnormalized) Siegel Eisenstein series is
\begin{equation}\label{eq:eisdef}
 E(s,g,\Phi)=\sum_{\gamma\in P^\Box(F)\backslash G^\Box(F)}
                     f_\Phi^{(s)}(\gamma g).
\end{equation}
The series converges for $\operatorname{Re}s$ sufficiently large and admits meromorphic continuation. It is regular at $s=0$ by \cite[Theorem~1(2)]{YamanaSW}. The normalizing Euler product is
\[
 b_n(s)=\prod_v b_{n,v}(s),
\]
where $b_{n,v}(s)=\prod_{j=1}^{n}L(2s+j,\eta_v^{n-j})$.

\begin{lemma}\label[lemma]{lem:eis-invariance}
On $G^\Box(\A_F)$ the Eisenstein series $E(s,g,\Phi)$ is right invariant under $\iota(K\times K)$ and transforms under $\iota(k_1,k_2)$ by $\kappa_r^r(k_1)\overline{\kappa_r^r(k_2)}$ for $k_i\in\prod_{u\mid\infty}K_{r,u}$. The same transformation laws hold for $E'(0,g,\Phi)$.
\end{lemma}
\begin{proof}
The finite sections are invariant under $\iota(K\times K)$ by \Cref{lem:schwartz}(iv). The Weil representation on $\Phi_u^0$ gives the characters $\kappa_{r,u}^r$ and $\overline{\kappa_{r,u}^r}$ on the two copies of $K_{r,u}$ (cf. \cite[Proposition~3.7]{LL}); the flat extension retains the character on $K_{n,u}$. These transformation laws pass to the Eisenstein series by its defining sum, meromorphic continuation and differentiation.
\end{proof}
\begin{lemma}\label[lemma]{lem:localLalg}
For every finite place $v$, $L(s,\Pi_v)$ is holomorphic and nonzero for $\operatorname{Re}s>0$, and $L(1/2,\Pi_v)\in\overline{\Q}^\times$.
\end{lemma}
\begin{proof}
The isobaric cuspidal constituents of $\Pi$ become regular algebraic after suitable half-integral norm twists. By \cite[Th\'eor\`eme~3.13]{Clozel}, their finite parts admit $\overline{\Q}$-structures. Since the norm twists and the modulus characters in normalized parabolic induction take values in $\overline{\Q}$ at finite places, each finite local component $\Pi_w$ of $\Pi$ on $\mathrm{GL}_n(E_w)$ admits a $\overline{\Q}$-structure. As $n=2r$ is even, the algebraicity of $L(1/2,\Pi_v)$ follows from \cite[Lemma~7.1.1]{GrobnerRaghuram}. By \Cref{ass:pi}(i) and preservation of temperedness under local base change, $L(s,\Pi_v)$ is holomorphic and nonzero for $\operatorname{Re}s>0$.
\end{proof}

At each real place $u$, the Harish--Chandra parameter in \Cref{ass:pi}(ii) gives (cf. \cite[(3.2)]{LL})
\[
 L(s+1/2,\Pi_u)=\prod_{j=1}^r\bigl(2(2\pi)^{-(s+j)}\Gamma(s+j)\bigr)^2.
\]
In particular, $L(s+1/2,\Pi_u)$ is holomorphic and nonzero at $s=0$, and $L(1/2,\Pi_u)\in(2\pi)^{-r(r+1)}\overline{\Q}^\times$.

Put
\[
 D_f(\Phi)=\iint_{[G]^2}\bar f(g_1)f(g_2) E'(0,\iota(g_1,g_2),\Phi)\,dg_1dg_2.
\]

\begin{proposition}\label[proposition]{prop:doubling}
\begin{equation}\label{eq:partialD}
 \frac{D_f(\Phi)}{\|f\|_{\pet}^2}
 =\frac{L^{S\,\prime}(1/2,\Pi)}{b_n^S(0)}\prod_{v\in S}Z_v(0).
\end{equation}
\end{proposition}
\begin{proof}
For $\operatorname{Re}s$ sufficiently large, unfolding the doubling integral gives (\cite[Proposition~2.3]{LiuI})
\[
 \frac{1}{\|f\|_{\pet}^2}\iint_{[G]^2}\bar f(g_1)f(g_2)E(s,\iota(g_1,g_2),\Phi)\,dg_1dg_2
 =\prod_v Z_v(s).
\]
The factor $\|f\|_{\pet}^2$ accounts for the normalization of the matrix coefficients in \Cref{sec:local}. For $v\notin S$, the unramified calculation and its identification with the local $L$-factor of the base change (\cite[\S2C and Remark~2.4]{LiuI}) give
\[
 Z_v(s)=\frac{L(s+1/2,\Pi_v)}{b_{n,v}(s)}.
\]
Consequently, by meromorphic continuation,
\begin{equation}\label{eq:doublingundiff}
 \frac{1}{\|f\|_{\pet}^2}\iint_{[G]^2}\bar f(g_1)f(g_2)E(s,\iota(g_1,g_2),\Phi)\,dg_1dg_2
 =\frac{L^S(s+1/2,\Pi)}{b_n^S(s)}\prod_{v\in S}Z_v(s).
\end{equation}
By \Cref{lem:localreg}, each $Z_v(s)$ for $v\in S$ is holomorphic at zero. The product $b_n^S(s)$ is holomorphic and nonzero there. By \Cref{lem:localLalg} and the archimedean formula for $L(s+1/2,\Pi_u)$, all $L(s,\Pi_v)$ for $v\in S$ are holomorphic and nonzero at $s=1/2$. By \Cref{ass:pi}(iii), $L(1/2,\Pi)=0$, so $L^S(1/2,\Pi)=0$. Differentiating \Cref{eq:doublingundiff} at $s=0$ gives the result. The rapid decay of cusp forms (\cite[Theorems~2.23--2.24]{MillerSchmid}) and the locally uniform moderate growth of the Eisenstein series (\cite[Theorem~2.3(1)]{BernsteinLapid}) justify differentiation under the integral.
\end{proof}

By the definition of $b_n(s)$, its product over finite places is
\[
 b_n^{\mathrm f}(0):=\prod_{v\nmid\infty}b_{n,v}(0)
 =\prod_{j=1}^r\zeta_F^{\mathrm f}(2j)L^{\mathrm f}(2j-1,\eta),
\]
where the superscript $\mathrm f$ means that the archimedean local factors are omitted. At every real place $u$,
\[
 b_{n,u}(0)=\prod_{j=1}^r(2^j(2\pi)^{-j}\Gamma(j))^2.
\]

\begin{lemma}\label[lemma]{lem:scalars}
\begin{equation}\label{eq:scalars}
 b_n^{\mathrm f}(0)\in(2\pi)^{dr(2r+1)}\overline{\Q}^\times,\qquad
 b_n(0)\in(2\pi)^D \overline{\Q}^\times.
\end{equation}
\end{lemma}
\begin{proof}
The critical special-value formulas for Dedekind zeta and the totally odd quadratic character, together with the displayed real factors of $b_n(0)$, give both assertions.
\end{proof}

\begin{corollary}\label[corollary]{cor:doublingalg}
For the chosen Schwartz functions,
\begin{equation}\label{eq:doublingalg}
 D_f(\Phi)=a\,\|f\|_{\pet}^2L'(1/2,\Pi)
\end{equation}
for some $a\in\overline{\Q}^\times$.
\end{corollary}
\begin{proof}
By \Cref{prop:doubling} and the vanishing of $L(1/2,\Pi)$, we have
\[
 \frac{D_f(\Phi)}{\|f\|_{\pet}^2}=aL'(1/2,\Pi),
 \qquad
 a=\frac{1}{b_n^S(0)}\prod_{v\in S}\frac{Z_v(0)}{L(1/2,\Pi_v)}.
\]
For each finite place $v\in S$,
\[
 \frac{Z_v(0)}{L(1/2,\Pi_v)}\in\overline{\Q}^{\times}
\]
by \Cref{lem:localLalg,lem:localdoublingalg,eq:matrixalg} and \Cref{lem:schwartz}(iii).

For the scalar holomorphic discrete series and $\Phi_u^0$, the proof of \cite[Proposition~3.7]{LL} identifies the local doubling integral at zero, up to the Weil constant, with the integral evaluated in \cite[Theorem~3.1]{Garrett}. With our choice of measure, Garrett's formula gives
\[
 Z_u(0)\in(2\pi)^{r^2}\overline{\Q}^{\times}.
\]
Together with the formula for $L(1/2,\Pi_u)$ above, this gives
\[
 \frac{Z_u(0)}{L(1/2,\Pi_u)}\in(2\pi)^{r(2r+1)}\overline{\Q}^{\times}.
\]
By \Cref{lem:scalars} and the algebraicity of $b_{n,v}(0)$ at finite places, $b_n^S(0)\in(2\pi)^{dr(2r+1)}\overline{\Q}^{\times}$. Thus $a\in\overline{\Q}^{\times}$.
\end{proof}

By \Cref{cor:doublingalg}, to show that $L'(1/2,\Pi)$ is a quotient of periods, it suffices to establish this property for $D_f(\Phi)$ and $\|f\|_{\pet}^2$. To obtain the explicit denominator in \Cref{thm:denominator}, we also need the following property of the doubling integral before integration in the first variable.

\begin{lemma}\label[lemma]{lem:doubling-pullback}
The function
\begin{equation}\label{eq:doubling-pullback}
 g_1\longmapsto\int_{[G]}E'(0,\iota(g_1,g_2),\Phi)f(g_2)\,dg_2
\end{equation}
belongs to $\pi\cap S(K)$.
\end{lemma}
\begin{proof}
We first unfold the integral for $\operatorname{Re}s$ sufficiently large to express it as an integral of right translates of $f$, and then use meromorphic continuation.

The unfolding in \cite[pp.~861--862, (2-2)--(2-3)]{LiuI}, with the first variable left unintegrated, gives
\[
 \int_{[G]}E(s,\iota(g_1,g_2),\Phi)f(g_2)\,dg_2
 =\int_{G(\A_F)}f(g_1h)f_\Phi^{(s)}(\mathbf w\iota(h^{-1},1))\,dh.
\]
By \Cref{cor:section-integrable} and the convergence of $\sum_{v\nmid\infty}q_v^{-2}$, the weight in the integral on the right is integrable on $G(\A_F)$. The right-hand side, being an integral of right translates of $f$, belongs to the Hilbert space completion of $\pi$. By \Cref{lem:eis-invariance}, the left-hand side is right $K$-invariant and transforms under the archimedean maximal compact subgroup by the lowest $K$-type character of $\pi$. Hence the integral belongs to $\pi\cap S(K)$.

It remains to justify that the meromorphic continuation and differentiation at $s=0$ preserve this membership. Put
\[
 I_s(g_1)=\int_{[G]}E(s,\iota(g_1,g_2),\Phi)f(g_2)\,dg_2.
\]
By \cite[Theorem~2.3(1) and the corollary at the end of Section~8]{BernsteinLapid}, the Eisenstein series has locally uniform moderate growth after clearing its poles. Together with the rapid decay of $f$, this gives an integrable majorant for the integrand after clearing the poles, locally uniform in $s$. Thus $I_s(g_1)$ is meromorphic in $s$ for every $g_1$ and is holomorphic at $s=0$, since the Eisenstein series is regular there.

Choose a basis $b_1,\ldots,b_m$ of $\pi\cap S(K)$. By the preceding unfolding argument, for $\operatorname{Re}s$ sufficiently large,
\begin{equation}\label{eq:pullback-basis}
 I_s(g_1)=\sum_{j=1}^m a_j(s)b_j(g_1).
\end{equation}
Choose points $h_1,\ldots,h_m$ such that the matrix $(b_j(h_i))_{i,j}$ is invertible. Evaluating \Cref{eq:pullback-basis} at these points gives
\[
 \begin{pmatrix}a_1(s)\\ \vdots\\a_m(s)\end{pmatrix}
 =(b_j(h_i))_{i,j}^{-1}
 \begin{pmatrix}I_s(h_1)\\ \vdots\\I_s(h_m)\end{pmatrix}.
\]
Thus each $a_j(s)$ extends meromorphically and is holomorphic at $s=0$. \Cref{eq:pullback-basis} then holds by meromorphic continuation for every $g_1$. Differentiating it at $s=0$ gives
\[
 I'_0=\sum_{j=1}^m a_j'(0)b_j\in\pi\cap S(K).
\]
Differentiation under the integral is justified by the same growth and decay estimates. This proves the assertion.
\end{proof}

\subsection{Fourier expansion and decomposition by places}\label{sec:fourier}
After restriction along $\iota$, we decompose the differentiated Eisenstein series according to the unique place at which a contributing Hermitian matrix is not represented by $V_v$. To justify this decomposition and the subsequent rearrangements, we establish absolute convergence and moderate growth of the Fourier expansion.

For $T\in\Herm_n(F)$ define
\[
 E_T(s,g,\Phi)=\int_{\Herm_n(F)\backslash\Herm_n(\A_F)}
 E(s,n(b)g,\Phi)\psi_T(b)^{-1}\,db,
\]
with the quotient measure induced by the self-dual measures of \Cref{sec:localarith}.
\begin{lemma}\label[lemma]{lem:fourier-invariance}
For each $T\in\Herm_n(F)$ the function $E_T(s,g,\Phi)$ on $G^\Box(\A_F)$ satisfies the transformation laws of \Cref{lem:eis-invariance}, as does its derivative at zero.
\end{lemma}
\begin{proof}
The assertion follows by integrating the transformation laws of \Cref{lem:eis-invariance} in the definition of $E_T(s,g,\Phi)$.
\end{proof}

For $T\in\Herm_n^\circ(F)$ put
\[
 \Diff(T,V)=\{v:\ T_v\text{ is not represented by }V_v\}.
\]
This set is nonempty by the incoherence of $V$. In the local Whittaker integrals, $T$ denotes its image $T_v$.

For $g_1,g_2\in G(\A_F)$ put $g=\iota(g_1,g_2)$.
\begin{proposition}\label[proposition]{prop:discrepancy}
If $g_1,g_2\in G(\A_F)$ satisfy $g_{i,v_j}=1$ for $i,j=1,2$, then $E'_T(0,g,\Phi)=0$ for every singular $T\in\Herm_n(F)$. For nonsingular $T$ the coefficient vanishes unless $\Diff(T,V)=\{w\}$ for a place $w$; in that case it equals
\begin{equation}\label{eq:Wproduct}
 W'_{T,w}(0,g_w,\Phi_w)\prod_{z\ne w}W_{T,z}(0,g_z,\Phi_z).
\end{equation}
\end{proposition}
\begin{proof}
The assertions follow from \cite[Proposition~3.10(2)]{LL}, since $g_{v_j}=1$ for $j=1,2$ and \Cref{lem:schwartz}(ii) holds, as in \cite[Proposition~2.1]{LiuII}.
\end{proof}

\begin{lemma}\label[lemma]{lem:fourierlattice}
For each $g_{\mathrm f}\in G^\Box(\A_{F,\mathrm f})$, there is a lattice $\Lambda\subset\Herm_n(F_\infty)$, independent of $g_\infty$, such that $b\mapsto E'(0,n(b)g,\Phi)$ on $\Herm_n(F_\infty)$ is $\Lambda$-periodic. The coefficient $E'_T(0,g,\Phi)$ vanishes unless $T\in\Lambda^\vee$, the dual lattice for the pairing $\langle T,b\rangle=\sum_{u\mid\infty}\tr(T_ub_u)$. For $T\in\Herm_n(F)\cap\Lambda^\vee$,
\[
 E'_T(0,g,\Phi)=\int_{\Lambda\backslash\Herm_n(F_\infty)}
 E'(0,n(b)g,\Phi)e^{-2\pi i\langle T,b\rangle}\,db,
\]
where $db$ is the probability Haar measure.
\end{lemma}
\begin{proof}
By smoothness of the finite flat section, choose an additive compact open subgroup $U_{\mathrm f}\subset\Herm_n(\A_{F,\mathrm f})$ such that $g_{\mathrm f}^{-1}n(U_{\mathrm f})g_{\mathrm f}$ fixes the finite section for all $s$. Then $b\mapsto E'(0,n(b)g,\Phi)$ is $U_{\mathrm f}$-invariant, independently of $g_\infty$. The subgroup
\[
 \Lambda=\{b\in\Herm_n(F):b_{\mathrm f}\in U_{\mathrm f}\}\subset\Herm_n(F_\infty)
\]
is a lattice (here $b_{\mathrm f}$ denotes the finite adelic image of $b$ and the inclusion uses the archimedean embeddings). Additive strong approximation gives
\[
 \Herm_n(\A_F)/(\Herm_n(F)+U_{\mathrm f})
 \simeq\Lambda\backslash\Herm_n(F_\infty).
\]
Fourier coefficients vanish unless the character $\psi_T$ is trivial on $U_{\mathrm f}$, in which case its real component is a character of this torus, so $T\in\Lambda^\vee$. The self-dual adelic measure gives volume one to $\Herm_n(F)\backslash\Herm_n(\A_F)$; its pushforward to the torus is therefore the probability Haar measure. The Fourier integral descends to the asserted formula.
\end{proof}

We use the following estimate for Fourier coefficients on a torus.

\begin{lemma}\label[lemma]{lem:torusfourier}
Let $A$ be a real Euclidean vector space, $\Lambda\subset A$ a lattice, and $\Lambda^\vee\subset A^*$ its dual lattice. For $h\in C^\infty(\Lambda\backslash A)$ and $T\in\Lambda^\vee$, put
\[
 \widehat h(T)=\int_{\Lambda\backslash A}h(b)e^{-2\pi i\langle T,b\rangle}\,db,
\]
where $db$ is the probability Haar measure. Let $\Delta_b$ be the Euclidean Laplacian. For every nonnegative integer $N$,
\[
 \widehat h(T)=\frac{\widehat{(1-\Delta_b)^Nh}(T)}{(1+(2\pi)^2\|T\|^2)^N},\qquad
 |\widehat h(T)|\le\frac{\|(1-\Delta_b)^Nh\|_\infty}{(1+(2\pi)^2\|T\|^2)^N},
\]
where $\|T\|$ is the dual Euclidean norm.
\end{lemma}
\begin{proof}
Write $e_T(b)=e^{-2\pi i\langle T,b\rangle}$ and let $\partial_j$ denote differentiation in an orthonormal coordinate direction on $A$. Integration by parts twice on $\Lambda\backslash A$ gives
\[
 \int h\,\partial_j^2e_T\,db=-\int\partial_jh\,\partial_je_T\,db
 =\int\partial_j^2h\,e_T\,db.
\]
Since $(1-\Delta_b)e_T=(1+(2\pi)^2\|T\|^2)e_T$, iteration gives the identity. The inequality follows by taking absolute values.
\end{proof}

\begin{proposition}\label[proposition]{prop:fourierestimate}
For every nonnegative integer $N$ there exists $M_N$ such that, for $g\in G^\Box(\A_F)$ and $T\in\Herm_n(F)$,
\[
 |E'_T(0,g,\Phi)|\ll_N (1+\|T\|^2)^{-N}
 (1+\|g_\infty\|+\|g_\infty^{-1}\|)^{M_N},
\]
where $\|T\|$ is a fixed Euclidean norm and the norms of the group elements are matrix norms in the defining representation. The estimates are uniform for $g_{\mathrm f}$ in a fixed finite subset of $G^\Box(\A_{F,\mathrm f})$.
\end{proposition}
\begin{proof}
We apply \Cref{lem:torusfourier} using the moderate growth of the Lie algebra derivatives of $E'(0,g,\Phi)$.
Choose $\Lambda$ as in \Cref{lem:fourierlattice}. It suffices to estimate the coefficients with $T\in\Lambda^\vee$.

Choose a Euclidean metric on $\Herm_n(F_\infty)$, and let $\Delta_b$ denote its Laplacian and $\|T\|$ the dual norm of $b\mapsto\langle T,b\rangle$. Applying \Cref{lem:torusfourier} to $b\mapsto E'(0,n(b)g,\Phi)$ gives
\[
 |E'_T(0,g,\Phi)|\le (1+(2\pi)^2\|T\|^2)^{-N}
 \sup_{b\in\Lambda\backslash\Herm_n(F_\infty)}|(1-\Delta_b)^NE'(0,n(b)g,\Phi)|.
\]

By \cite[Theorem~2.3(1)]{BernsteinLapid}, the Eisenstein series is meromorphic with values in smooth functions of uniform moderate growth. Since it is regular at zero, $E'(0,g,\Phi)$ and all its right Lie algebra derivatives are of moderate growth. For $X$ in the real Lie algebra of $N^\Box$, differentiation in the direction $X$ at $n(b)g$ is right differentiation by $\operatorname{Ad}(g^{-1})X$. Its coefficients in a fixed Lie algebra basis are bounded by powers of $1+\|g_\infty\|+\|g_\infty^{-1}\|$, with the matrix norm in the statement. Taking $b$ in a compact fundamental parallelepiped of $\Lambda$, we obtain from the preceding estimate
\[
 |E'_T(0,g,\Phi)|\ll_N (1+\|T\|^2)^{-N}
 (1+\|g_\infty\|+\|g_\infty^{-1}\|)^{M_N}
\]
for some $M_N$. For a fixed finite set of $g_{\mathrm f}$, take the maximum of the constants and exponents.
\end{proof}

\begin{corollary}\label[corollary]{cor:fourierconv}
For each $g_{\mathrm f}\in G^\Box(\A_{F,\mathrm f})$, the Fourier series of $E'(0,g,\Phi)$ converges absolutely and locally uniformly in $g_\infty$, and for some $M$ one has
\[
 \sum_{T\in\Herm_n(F)}|E'_T(0,g,\Phi)|\ll
 (1+\|g_\infty\|+\|g_\infty^{-1}\|)^M.
\]
The estimates are uniform for $g_{\mathrm f}$ in a fixed finite subset of $G^\Box(\A_{F,\mathrm f})$.
\end{corollary}
\begin{proof}
Apply \Cref{prop:fourierestimate} with $2N>dn^2$ and sum over the dual lattice in \Cref{lem:fourierlattice}. Local uniform convergence follows from the Weierstrass test.
\end{proof}

Let $\mathcal C$ be the set of representatives chosen at the end of \Cref{sec:globaldata}. For $g_i\in G(\A_F)$ with $g_{i,\mathrm f}\in\mathcal C$, define
\begin{align*}
 E'_{\mathrm{fin}}(0,g,\Phi)
 &=\sum_{\substack{T\in\Herm_n^\circ(F)\\
                 \Diff(T,V)=\{v\}\ \text{for some }v\nmid\infty}}E'_T(0,g,\Phi),\\
 E'_u(0,g,\Phi)
 &=\sum_{\substack{T\in\Herm_n^\circ(F)\\
                 \Diff(T,V)=\{u\}}}E'_T(0,g,\Phi),\qquad u\mid\infty.
\end{align*}
\begin{corollary}\label[corollary]{cor:decomp}
For $g_{i,\mathrm f}\in\mathcal C$,
\begin{equation}\label{eq:decomp}
 E'(0,g,\Phi)=E'_{\mathrm{fin}}(0,g,\Phi)+\sum_{u\mid\infty}E'_u(0,g,\Phi).
\end{equation}
The defining series for $E'_{\mathrm{fin}}$ and $E'_u$ converge absolutely and locally uniformly in $g_{1,\infty},g_{2,\infty}$.
\end{corollary}
\begin{proof}
By Fourier inversion and \Cref{cor:fourierconv},
\[
 E'(0,g,\Phi)=\sum_{T\in\Herm_n(F)}E'_T(0,g,\Phi).
\]
By \Cref{prop:discrepancy}, every nonzero coefficient has nonsingular $T$ and $\Diff(T,V)=\{v\}$ for a place $v$. The definitions of $E'_{\mathrm{fin}}$ and $E'_u$ partition these indices, so absolute convergence gives \Cref{eq:decomp}.
\end{proof}

In the coordinates of \Cref{sec:notation}, the restriction of $\psi_T$ along
\[
 \iota(n(b_1),n(b_2))=n(\operatorname{diag}(b_1,-b_2))
\]
is the character $\psi_{T_1}\otimes\overline{\psi_{T_2}}$, where $T_1,T_2$ are the diagonal blocks of $T$. We call the Fourier coefficient with respect to this character the $(T_1,T_2)$-Fourier coefficient on the product. At fixed finite components we take the Fourier projection in the real unipotent variables, as in \Cref{lem:fourierlattice}, retaining the adelic normalization.

\subsection{Finite-place contributions}\label{sec:finite}
We show that the classical function associated to the restriction of $E'_{\mathrm{fin}}$ along $\iota$ is holomorphic in the first variable and antiholomorphic in the second, and that its Fourier coefficients belong to
\[
 \sum_{v\nmid\infty}\overline{\Q}\log q_v\subset\Pper.
\]

\paragraph{Archimedean Whittaker functions.}
At a real place $u$, let $T_u>0$ and $g_u=n(X_u)m(a_u)$, and put $Y_u=a_ua_u^*$. With the measure of \Cref{sec:localarith}, the transformation law under the Siegel parabolic and \cite[Proposition~4.5(2)]{LiuI}, which gives the formula at the identity, yield
\begin{equation}\label{eq:positivewhittaker}
 W_{T,u}(0,g_u,\Phi_u^0)=c_n^+(\det Y_u)^{n/2}
 e^{2\pi i\tr(T_u(X_u+iY_u))},
\end{equation}
where
\[
 c_n^+=\gamma_{V_u,\psi_{F,u}}^n\frac{(2\pi)^{n^2}}{\Gamma_n(n)},\qquad
 \Gamma_n(n)=(2\pi)^{n(n-1)/2}\prod_{j=1}^n\Gamma(j).
\]
The constant $c_n^+$ is independent of $u$ since $V_u$ is positive definite of dimension $n$ and $\psi_{F,u}(t)=e^{2\pi it}$ at every real place.

\begin{lemma}\label[lemma]{lem:whittakerconstant}
The constant $c_n^+$ satisfies
\[
 c_n^+\in(2\pi)^{r(2r+1)}\overline{\Q}^\times,\qquad
 \frac{(c_n^+)^d}{b_n^{\mathrm f}(0)}\in\overline{\Q}^\times.
\]
\end{lemma}
\begin{proof}
The first assertion follows from the formula for $c_n^+$, since the Weil constant is a root of unity and the factorials are integers. The second follows from \Cref{lem:scalars}.
\end{proof}

\paragraph{Classical Fourier expansions.}
Take $g_{i,\mathrm f}\in\mathcal C$ as chosen at the end of \Cref{sec:globaldata}. Use the classical coordinates of \Cref{eq:classical-coordinates} in each variable:
\[
 g_{i,\infty}=n(X_i)m(a_i),\qquad Y_i=a_ia_i^*,\qquad \tau_i=X_i+iY_i.
\]
Put $g=\iota(g_1,g_2)$. In the coordinates on $W^\Box$ of \Cref{sec:notation},
\[
 g_\infty=n(\operatorname{diag}(X_1,-X_2))m(\operatorname{diag}(a_1,a_2)).
\]
As in \Cref{sec:globaldata}, divide by $\prod_{i,u\mid\infty}(\det Y_{i,u})^{n/2}$ to obtain the classical function. For $E'_T(0,g,\Phi)$ and $E'_{\mathrm{fin}}(0,g,\Phi)$ this is independent of the choices of $a_i$ by \Cref{lem:fourier-invariance} and the triviality of $\kappa_{r,u}^r$ on $K_{r,u}\cap M(F_u)$.

For $T\in\Herm_n(F)$ write
\[
 T=\begin{pmatrix}T_1&T_{12}\\T_{12}^*&T_2\end{pmatrix},
\]
where $T_i\in\Herm_r(F)$ and $T_{12}\in\mathrm{Mat}_r(E)$. For $T\in\Herm_n^\circ(F)$ with $\Diff(T,V)=\{v\}$ for a finite place $v$, put
\begin{align*}
 a(T;g_{1,\mathrm f},g_{2,\mathrm f})={}&\frac{(c_n^+)^d}{b_n^{\mathrm f}(0)}
 b_{n,v}(0)W'_{T,v}(0,g_v,\Phi_v)\\
 &\cdot\prod_{\substack{z\nmid\infty\\z\ne v}}
 b_{n,z}(0)W_{T,z}(0,g_z,\Phi_z).
\end{align*}
For almost all $z$, we have $z\notin S$, $T_z$ is unimodular integral, and $g_z\in K_{n,z}$. Hence the corresponding factors in the product are one by the unramified Whittaker formula.

\begin{lemma}\label[lemma]{lem:finiteindex}
For $T\in\Herm_n^\circ(F)$ with $\Diff(T,V)=\{v\}$ for a finite place $v$, one has $T>0$ and
\[
 \frac{E'_T(0,g,\Phi)}{\prod_{i,u\mid\infty}(\det Y_{i,u})^{n/2}}
 =a(T;g_{1,\mathrm f},g_{2,\mathrm f})q^{T_1}(\tau_1)\overline{q^{T_2}(\tau_2)},
\]
where $a(T;g_{1,\mathrm f},g_{2,\mathrm f})\in\overline{\Q}\log q_v$.
\end{lemma}
\begin{proof}
Since $T$ is represented by $V_u$ at every real place $u$, it is totally positive definite. At each $u$ the trace in \Cref{eq:positivewhittaker} is
\[
 \tr\bigl(T_u\operatorname{diag}(\tau_{1,u},-\bar\tau_{2,u})\bigr)
 =\tr(T_{1,u}\tau_{1,u})-\tr(T_{2,u}\bar\tau_{2,u}).
\]
Substituting \Cref{eq:positivewhittaker} in \Cref{eq:Wproduct} gives the displayed formula. The algebraicity assertion follows from \Cref{lem:localalg,lem:whittakerconstant}, since $b_{n,z}(0)\in\overline{\Q}$ at finite places.
\end{proof}

\paragraph{Fourier expansion of the restriction along $\iota$.}
For $g_{i,\mathrm f}\in\mathcal C$, consider the Fourier expansion of the classical function associated to $(g_1,g_2)\mapsto E'_{\mathrm{fin}}(0,\iota(g_1,g_2),\Phi)$. By \Cref{lem:finiteindex}, to obtain the coefficient of $q^{T_1}(\tau_1)\overline{q^{T_2}(\tau_2)}$, we sum $a(T;g_{1,\mathrm f},g_{2,\mathrm f})$ over $T$ with diagonal blocks $T_1,T_2$ and $\Diff(T,V)=\{v\}$ for some finite place $v$. The following lemma shows that only finitely many terms are nonzero.
\begin{lemma}\label[lemma]{lem:finiteblocks}
For fixed $g_{i,\mathrm f}\in\mathcal C$ and $T_1,T_2\in\Herm_r(F)$, only finitely many $T_{12}\in\mathrm{Mat}_r(E)$ with $T\in\Herm_n^\circ(F)$ and $\Diff(T,V)=\{v\}$ for a finite place $v$ satisfy $a(T;g_{1,\mathrm f},g_{2,\mathrm f})\ne0$.
\end{lemma}
\begin{proof}
By \Cref{lem:finiteindex}, a contributing matrix $T$ is totally positive definite. At each real place $u$, its Hilbert--Schmidt norm satisfies
\[
 \|T_u\|_{\mathrm{HS}}\le\tr(T_u)=\tr(T_{1,u})+\tr(T_{2,u}).
\]
Thus the contributing matrices lie in a bounded subset of $\Herm_n(F_\infty)$. By \Cref{lem:fourierlattice}, they belong to a fixed lattice, whose intersection with a bounded subset is finite.
\end{proof}

For $T_1,T_2\in\Herm_r(F)$ and $g_{i,\mathrm f}\in\mathcal C$ put
\[
 a_{\mathrm{fin}}(T_1,T_2;g_{1,\mathrm f},g_{2,\mathrm f})=
 \sum_{\substack{T\in\Herm_n^\circ(F)\ \text{with diagonal blocks }T_1,T_2\\
                    \Diff(T,V)=\{v\}\ \text{for some }v\nmid\infty}}a(T;g_{1,\mathrm f},g_{2,\mathrm f}).
\]
Only finitely many summands are nonzero by \Cref{lem:finiteblocks}.

\begin{corollary}\label[corollary]{cor:finite}
For $g_{i,\mathrm f}\in\mathcal C$, the classical function associated to $E'_{\mathrm{fin}}(0,g,\Phi)$ is given by the absolutely and locally uniformly convergent series
\[
 \frac{E'_{\mathrm{fin}}(0,g,\Phi)}{\prod_{i,u\mid\infty}(\det Y_{i,u})^{n/2}}
 =\sum_{T_1,T_2>0}a_{\mathrm{fin}}(T_1,T_2;g_{1,\mathrm f},g_{2,\mathrm f})
 q^{T_1}(\tau_1)\overline{q^{T_2}(\tau_2)}.
\]
The coefficients vanish unless $T_1,T_2>0$ and satisfy
\begin{equation}\label{eq:finitecoeff}
 a_{\mathrm{fin}}(T_1,T_2;g_{1,\mathrm f},g_{2,\mathrm f})\in\sum_{v\nmid\infty}\overline{\Q}\log q_v\subset\Pper.
\end{equation}
The sum is holomorphic in $\tau_1$ and antiholomorphic in $\tau_2$.
\end{corollary}
\begin{proof}
The Fourier expansion and the assertions on its coefficients follow from \Cref{lem:finiteindex,lem:finiteblocks}. For a compact subset of the classical domain in $(\tau_1,\tau_2)$, take $a_{i,u}=Y_{i,u}^{1/2}$ for each real place $u$. Then the corresponding $g_{i,\infty}$ lie in compact subsets of $G(F_\infty)$, and $\prod_{i,u\mid\infty}(\det Y_{i,u})^{-n/2}$ is bounded on the given compact subset. Absolute and locally uniform convergence of the displayed series follows from \Cref{cor:fourierconv} by grouping terms with the same diagonal blocks. Each summand is holomorphic in $\tau_1$ and antiholomorphic in $\tau_2$; local uniform convergence implies that the sum has the same properties.
\end{proof}

\section{Special cycles and the archimedean comparison}\label{sec:data}
Retain the incoherent Hermitian space $V$, its finite part $V_{\mathrm f}$, the set $\mathcal C$ of representatives of $G(F)\backslash G(\A_{F,\mathrm f})/K$, the Schwartz functions $\phi_1,\phi_2$ and the set $S$ chosen in \Cref{sec:globaldata}. As in that subsection, $g_i=(g_{i,\infty},g_{i,\mathrm f})\in G(\A_F)$ for $i=1,2$.
\subsection{Kudla's cycles}\label{sec:cycles}
To study the archimedean contributions $E'_u(0,g,\Phi)$ in the decomposition of \Cref{sec:fourier}, we introduce coherent Hermitian spaces $V[u]$ and Kudla's cycles on their unitary Shimura varieties.

\paragraph{Unitary Shimura varieties.}
For each real place $u$, let $V[u]$ be the Hermitian space over $E$ with finite part isomorphic to $V_{\mathrm f}$, signature $(n-1,1)$ at $u$, and positive definite at every other real place. Its existence and uniqueness up to isometry follow from Landherr's theorem (\cite[Theorem~3.1]{GrossIncoherent}) and the incoherence of $V$. Fix identifications $V[u]_f\simeq V_{\mathrm f}$ and put $H[u]=U(V[u])$. Write $\omega^{[u]}$ for the adelic Weil representation on $\mathcal S((V[u]\otimes_F\A_F)^r)$ with the same additive and splitting characters as $\omega$; its finite part is identified with $\omega_{\mathrm f}$. Since $F\ne\Q$, there is another real place at which $V[u]$ is positive definite, so $V[u]$ is anisotropic over $E$.

Choose a sufficiently small neat compact open subgroup $L=\prod_{v\nmid\infty}L_v\subset U(V_{\mathrm f})$ fixing the finite Schwartz functions, with $L_v=\operatorname{Stab}_{U(V_v)}(\Lambda_v)$ at almost all places. Let $X_{L,u}$ be the associated unitary Shimura variety. It is smooth projective of dimension $n-1$. With $\mathcal D_u$ the space of negative lines in $V[u]_u$, its complex uniformization is
\[
 X_{L,u}(\C)=H[u](F)\backslash
               (\mathcal D_u\times H[u](\A_{F,\mathrm f})/L).
\]
The varieties and their special cycles are defined over number fields (\cite[\S4]{LL}).

\paragraph{Special cycles.}
For $T\in\Herm_r(F)$ put $(V_{\mathrm f}^r)_T=\{x\in V_{\mathrm f}^r:T(x)=T\}$. For $T>0$ and an $L$-invariant $\phi\in\mathcal S(V_{\mathrm f}^r)$, define Kudla's cycle by
\[
 Z_T(\phi)_{L,u}=\sum_{x\in L\backslash (V_{\mathrm f}^r)_T}\phi(x)Z(x)_{L,u},
\]
where $Z(x)_{L,u}$ is the cycle of codimension $r$ defined in \cite[Definition~4.1]{LL}. In the complex uniformization its support is contained in the union of the images of pairs $(z,h)$ for which there exists $x'\in V[u]^r$ with $T(x')=T$ perpendicular to $z$ and $h^{-1}x'$ belongs to the $L$-orbit of a tuple $x$ with $\phi(x)\ne0$. The sum is finite on the support of $\phi$.

For $g_{i,\mathrm f}\in\mathcal C$, the function $\omega_{\mathrm f}(g_{i,\mathrm f})\phi_i$ is $L$-invariant because the actions of $G(\A_{F,\mathrm f})$ and $U(V_{\mathrm f})$ commute under the Weil representation. Since $g_{i,v_j}=1$ for $i,j=1,2$, the local components at $v_1,v_2$ are unchanged and the pair satisfies the support condition of \Cref{lem:schwartz}(ii). For $u\mid\infty$ and $T_i\in\Herm_r(F)$, put
\[
 Z_{i,T_i,u}(g_{i,\mathrm f})=\begin{cases}
 Z_{T_i}(\omega_{\mathrm f}(g_{i,\mathrm f})\phi_i)_{L,u},&T_i>0,\\
 0,&\text{otherwise}.
 \end{cases}
\]

\begin{lemma}\label[lemma]{lem:disjoint}
\begin{enumerate}[label=(\roman*)]
\item For $g_{i,\mathrm f}\in\mathcal C$, if $x\in V[u]^r$ and $h\in H[u](\A_{F,\mathrm f})$ satisfy $(\omega_{\mathrm f}(g_{i,\mathrm f})\phi_i)(h^{-1}x)\ne0$, then $T(x)$ is nonsingular.
\item For $g_{i,\mathrm f}\in\mathcal C$, the supports of $Z_{1,T_1,u}(g_{1,\mathrm f})$ and $Z_{2,T_2,u}(g_{2,\mathrm f})$ are disjoint.
\end{enumerate}
\end{lemma}
\begin{proof}
(i) At $v=v_1$, we have $\phi_{i,v}(h_v^{-1}x_v)\ne0$ since $g_{i,v}=1$. By \Cref{lem:schwartz}(iii), choose $y\in V_v^r$ with $\phi_{3-i,v}(y)\ne0$. If $i=1$, the tuple $(h_v^{-1}x_v,y)$ belongs to $\supp(\phi_{1,v}\otimes\bar\phi_{2,v})$; if $i=2$, the tuple $(y,h_v^{-1}x_v)$ belongs to that support. By \Cref{lem:schwartz}(ii), in either case the tuple is a basis of $V_v$. Hence the entries of $x$ are linearly independent over $E$. Since $V[u]$ is positive definite at every real place other than $u$, $T(x)$ is nonsingular.

(ii) It suffices to consider $T_1,T_2>0$. For tuples $x^{(i)}\in(V_{\mathrm f}^r)_{T_i}$ with $(\omega_{\mathrm f}(g_{i,\mathrm f})\phi_i)(x^{(i)})\ne0$, the $L$-invariance of the functions and \Cref{lem:schwartz}(ii) give
\[
 (L_{v_1}x^{(1)}_{v_1},L_{v_1}x^{(2)}_{v_1})\subset (V_{v_1}^{n})_{\mathrm{reg}}.
\]
The geometric disjointness criterion of \cite[Lemma~6.4(1)]{LL} applies: its proof uses only this local condition and the complex uniformization of the nearby Shimura variety. Thus $Z(x^{(1)})_{L,u}$ and $Z(x^{(2)})_{L,u}$ have disjoint supports. The assertion follows from the finite sums defining the cycles.
\end{proof}

\subsection{Homological triviality of Kudla's cycles}\label{sec:homtriv}
We modify the Schwartz functions by Hecke operators so that the associated Kudla cycles are homologically trivial, while preserving the properties in \Cref{lem:schwartz}.

Enlarge the set $S$ chosen in \Cref{sec:globaldata}, if necessary, so that $L_v=\operatorname{Stab}_{U(V_v)}(\Lambda_v)$ for every $v\notin S$. Let $\chi_\pi^S$ be the character of the spherical Hecke algebra of $U(V_{\mathrm f})$ at the split places outside $S$, obtained from the spherical characters of $\pi_v$ by the split Satake isomorphism (cf. \cite[Definition~6.8]{LL}).

By \Cref{cor:heckealg}, $\chi_\pi^S$ takes values in $\overline{\Q}$.

For a Hecke operator $\mathsf t$, write $\mathsf t^*$ for its action by correspondences on cycles and cohomology.

\begin{proposition}\label[proposition]{prop:hecke}
There is a product $\mathsf t=\prod_v\mathsf t_v$ of local spherical Hecke operators on $U(V_{\mathrm f})$, with coefficients in $\overline{\Q}$, such that $\mathsf t_v=1$ except at finitely many split places outside $S$, each $\mathsf t_v$ has eigenvalue one under $\chi_\pi^S$ and
\[
 \mathsf t^* H^{2r}_{\mathrm{dR}}(X_{L,u}/\overline{\Q})=0\qquad(u\mid\infty).
\]
Replacing $\phi_i$ by $\mathsf t\phi_i$ preserves the support condition in \Cref{lem:schwartz}(ii) and every central local doubling integral $Z_v(0)$.
\end{proposition}
\begin{proof}
The proof of \cite[Proposition~6.9(1)]{LL} applies under our hypotheses. By Matsushima's formula, the automorphic representations contributing to the localization at $\ker\chi_\pi^S$ have the same Hecke eigenvalues as $\pi$ at the split places outside $S$. By \cite[Theorem~A]{Ram}, their base changes are isomorphic to $\Pi$. By \cite[Theorem~1.7.1]{KMSW}, their archimedean components are tempered, so they contribute only to cohomology in degree $n-1$. In particular,
\[
 H^{2r}_{\mathrm{dR}}(X_{L,u}/\overline{\Q})_{\ker\chi_\pi^S}=0
 \qquad(u\mid\infty).
\]
For every Hecke character $\lambda$ occurring in $\bigoplus_{u\mid\infty}H^{2r}_{\mathrm{dR}}(X_{L,u}/\overline{\Q})$, choose a local spherical Hecke operator $\mathsf h$ at a split place outside $S$ such that $\lambda(\mathsf h)\ne\chi_\pi^S(\mathsf h)$. A sufficiently high power of
\[
 \frac{\mathsf h-\lambda(\mathsf h)\,1}
 {\chi_\pi^S(\mathsf h)-\lambda(\mathsf h)}
\]
annihilates the generalized eigenspace for $\lambda$ and has eigenvalue one under $\chi_\pi^S$. Taking the product over the finitely many characters $\lambda$ and grouping the factors by places gives $\mathsf t$. The eigenvalues are algebraic because the Hecke action is defined over $\overline{\Q}$.

By the compatibility of the spherical Hecke actions on $\mathbf 1_{\Lambda_v^r}$ at split places \cite[Proposition~A.5]{LiuI}, as used in \cite[Proposition~6.10(1)]{LL}, applying $\mathsf t_v$ to both Schwartz functions multiplies $Z_v(0)$ by $\chi_\pi^S(\mathsf t_v)\overline{\chi_\pi^S(\mathsf t_v)}=1$. The support condition in \Cref{lem:schwartz}(ii) is preserved because $v_1,v_2\in S$.
\end{proof}

Choose $\mathsf t$ as in \Cref{prop:hecke}.
\begin{corollary}\label[corollary]{cor:modified-data}
For every $g_{i,\mathrm f}\in\mathcal C$ and $u\mid\infty$, the cycles $Z_{T_i}(\omega_{\mathrm f}(g_{i,\mathrm f})\mathsf t\phi_i)_{L,u}$ with $T_i>0$ are homologically trivial. The pair $\mathsf t\phi_1,\mathsf t\phi_2$ satisfies the conditions in \Cref{lem:schwartz} and is $L$-invariant.
\end{corollary}
\begin{proof}
Since $G(\A_{F,\mathrm f})$ and $U(V_{\mathrm f})$ act commutatively under the Weil representation, \cite[Lemma~4.4]{LL} gives
\begin{align*}
 Z_{T_i}(\omega_{\mathrm f}(g_{i,\mathrm f})\mathsf t\phi_i)_{L,u}
 &=Z_{T_i}(\mathsf t\omega_{\mathrm f}(g_{i,\mathrm f})\phi_i)_{L,u}\\
 &=\mathsf t^*Z_{T_i}(\omega_{\mathrm f}(g_{i,\mathrm f})\phi_i)_{L,u}.
\end{align*}
By \Cref{prop:hecke}, $\mathsf t^*$ annihilates $H^{2r}_{\mathrm{dR}}(X_{L,u}/\overline{\Q})$. Compatibility of the cycle class map with Hecke correspondences gives
\[
 \operatorname{cl}_{\mathrm{dR}}(Z_{T_i}(\omega_{\mathrm f}(g_{i,\mathrm f})\mathsf t\phi_i)_{L,u})=0.
\]
By \Cref{prop:hecke}, the modified pair satisfies conditions (ii) and (iii) of \Cref{lem:schwartz}. Since the Hecke operators have algebraic coefficients and rational Haar volumes, the modified functions have algebraic values; they are factorizable and their local components are unchanged at almost all places. Thus \Cref{lem:schwartz}(i) holds. They are $L$-invariant because each $\mathsf t_v$ acts through the spherical Hecke algebra for $L_v$ at the places of modification.

Since the actions of $G(\A_{F,\mathrm f})$ and $U(V_{\mathrm f})$ commute, the modified functions remain $K$-invariant. In particular, the sections at $s=0$ are right $\iota(K_v\times K_v)$-invariant. Recall that the restriction of the flat section $f_{\Phi_v}^{(s)}$ to $K_{n,v}$ is independent of $s$. At each place of modification, $\iota(K_v\times K_v)\subset K_{n,v}$, so the right invariance on $K_{n,v}$, and hence on $G^\Box(F_v)=P^\Box(F_v)K_{n,v}$, holds for every $s$. At other places the sections are unchanged. This proves \Cref{lem:schwartz}(iv).
\end{proof}

\subsection{Green currents}\label{sec:greencurrents}
From now on, we write $\phi_i$ for $\mathsf t\phi_i$ and enlarge $S$ to contain the places where $\mathsf t_v\ne1$. The notation $\Phi_{\mathrm f}$, $\Phi$, $E(s,g,\Phi)$ and $Z_{i,T_i,u}(g_{i,\mathrm f})$ will refer to the modified pair. By \Cref{cor:modified-data}, the properties in \Cref{lem:schwartz} are preserved, so the results of \Cref{sec:doubling} apply to the modified data.

\paragraph{Local differential forms.}
We use the superconnection construction of Bismut--Gillet--Soul\'e \cite[Theorem~1.15]{BGS}, with the conventions of Garc\'ia--Sankaran \cite[\S2]{GS}. We equip $V[u]_u$ with the Hermitian form $Q=2(\ ,\ )_{V[u]_u}$, so that their moment matrix agrees with ours after translating the Hermitian convention. Let $\mathcal E$ be the tautological line bundle on $\mathcal D_u$ with metric induced by $-Q$. For $x=(x_1,\ldots,x_m)\in V[u]_u^m$, let $s_x$ be the section of $(\mathcal E^\vee)^{\oplus m}$ given by $s_x(z)=(Q(x_j,\cdot)|_z)_{j=1}^m$. Its zero locus is $\mathcal D_{u,x}=\{z\in\mathcal D_u:z\perp x_j\text{ for all }j\}$.

Let $\nabla_x$ be the Koszul superconnection associated with $s_x$ on $\bigwedge^\bullet(\mathcal E^{\oplus m})$, with the normalization in \cite[(2.2.13)]{GS}. Define the supertrace form and the number-operator form as in \cite[(2.2.14)]{GS}:
\begin{align*}
 \varphi^o(x)[2j]&=\left(\frac{i}{2\pi}\right)^j\operatorname{tr}_s(e^{\nabla_x^2})[2j],\\
 \nu^o(x)[2j]&=\left(\frac{i}{2\pi}\right)^j\operatorname{tr}_s(Ne^{\nabla_x^2})[2j].
\end{align*}
Here $\operatorname{tr}_s$ is the supertrace, $N$ is the number operator acting by $-k$ on exterior degree $k$, and $[2j]$ denotes the $(j,j)$-component. Put
\begin{equation}\label{eq:KM-normalization}
 \varphi(x)=e^{-2\pi\tr T(x)}\varphi^o(x).
\end{equation} By \cite[Proposition~2.4.4 and Lemma~2.4.6]{GS}, $\varphi(x)[2m]$ is closed in $z$ and is Schwartz in $x$. By the proof of \cite[Lemma~2.4.6]{GS}, in particular (2.4.5)--(2.4.6) therein, the Schwartz estimates, including those for derivatives in $x$ and $z$, are uniform on compact subsets of $\mathcal D_u$.

\paragraph{Local Green currents.}
For $x\in V[u]_u^m$ and $\operatorname{Re}\rho$ sufficiently large, put
\begin{equation}\label{eq:local-green-def}
 \mathfrak g^o(x;\rho)=\int_1^\infty\nu^o(\sqrt t\,x)[2m-2]\frac{dt}{t^{1+\rho}}.
\end{equation}
By \cite[(2.6.4) and Proposition~2.6.6]{GS}, this family of currents admits meromorphic continuation to a neighborhood of $\rho=0$. If $T(x)$ is nonsingular, it is holomorphic there and $\mathfrak g^o(x):=\mathfrak g^o(x;0)$ is a locally integrable $(m-1,m-1)$-form, smooth outside $\mathcal D_{u,x}$, by \cite[(2.6.1)--(2.6.2)]{GS}. For any cycle $Z$ write $|Z|$ for its support and $\delta_Z$ for its current of integration; use $d^c=(\partial-\bar\partial)/(2(2\pi i))$.

\paragraph{Global Green currents.}
For $m=r,n$, $T\in\Herm_m^\circ(F)$, $\phi\in\mathcal S(V_{\mathrm f}^m)^L$ and $Y=(Y_w)_{w\mid\infty}$ with $Y_w=a_wa_w^*>0$, let $\mathfrak g_{T,u}(Y;\phi)$ be the Green current of \cite[Definition~4.4.2]{GS}. In the complex uniformization it is given by
\begin{equation}\label{eq:global-green-def}
 \mathfrak g_{T,u}(Y;\phi)=\operatorname{CT}_{\rho=0}
 \sum_{\substack{x\in V[u]^m\\T(x)=T}}\phi(h^{-1}x)\mathfrak g^o(x_u a_u;\rho),
\end{equation}
where $\operatorname{CT}$ denotes the constant term of the meromorphic continuation in \cite[(4.4.8)]{GS}. The additional term in their Definition~4.4.2 vanishes for nonsingular $T$. The construction is independent of the choice of $a_w$ by \cite[Proposition~2.6.6(ii)]{GS}.

For $g_{i,\mathrm f}\in\mathcal C$ and $T_i\in\Herm_r^\circ(F)$, denote the corresponding Kudla--Millson Green current by
\[
 \mathfrak g^{\mathrm{KM}}_{i,T_i,u}(Y_i;g_{i,\mathrm f})=\mathfrak g_{T_i,u}(Y_i;\omega_{\mathrm f}(g_{i,\mathrm f})\phi_i).
\]
Define the smooth form $\xi_{i,T_i,u}(Y_i;g_{i,\mathrm f})$ in the complex uniformization by
\begin{equation}\label{eq:smooth-green-form}
\begin{aligned}
 &\xi_{i,T_i,u}(Y_i;g_{i,\mathrm f})(z,h)\\
 &\qquad=\sum_{\substack{x\in V[u]^r\\T(x)=T_i}}
 (\omega_{\mathrm f}(g_{i,\mathrm f})\phi_i)(h^{-1}x)\varphi^o(x_u a_{i,u})[2r].
\end{aligned}
\end{equation}
By \cite[Proposition~4.4.1]{GS},
\begin{equation}\label{eq:greeneq}
 \ddc\mathfrak g^{\mathrm{KM}}_{i,T_i,u}(Y_i;g_{i,\mathrm f})+\delta_{Z_{i,T_i,u}(g_{i,\mathrm f})}=\xi_{i,T_i,u}(Y_i;g_{i,\mathrm f}).
\end{equation}
The Green current is smooth away from the support of the cycle. If $T_i$ is not totally positive, the cycle is zero and the Green form is smooth.

\subsection{Kudla--Millson theta forms}\label{sec:thetaforms}
We relate the Kudla--Millson theta series to the smooth forms in \Cref{eq:greeneq}. The homological triviality of the cycles then implies exactness of the theta forms.

\paragraph{Theta series.}
Write $\varphi_{\mathrm{KM},u}(x,z)$ for the closed $(r,r)$-form $\varphi(x)[2r]$ of \Cref{sec:greencurrents}. For $i=1,2$ let $\varphi_{i,u}$ be the tensor of this form at $u$, the positive Gaussians at the other real places and the finite function $\phi_i$. Write $\varphi_{i,u,\infty}$ for its archimedean part. For $(z,h)\in\mathcal D_u\times H[u](\A_{F,\mathrm f})$, put
\[
 \Theta_{i,u}(g_i;z,h)=\sum_{x\in V[u]^r}
                (\omega^{[u]}(g_i)\varphi_{i,u})(h^{-1}x;z).
\]
Here $h$ acts only on the finite part of the tuple. The summands are closed $(r,r)$-forms in $z$.

For $g_i\in G(\A_F)$ and $T_i\in\Herm_r(F)$, put
\[
 \Theta_{i,T_i,u}(g_i;z,h)=\sum_{\substack{x\in V[u]^r\\T(x)=T_i}}
             (\omega^{[u]}(g_i)\varphi_{i,u})(h^{-1}x;z).
\]
Changing the rational summation variable shows that the two sums are $H[u](F)$-invariant. They are right $L$-invariant in $h$ since $\phi_i$ is $L$-invariant. We write $\Theta_{i,u}(g_i)$ and $\Theta_{i,T_i,u}(g_i)$ for the resulting sums on $X_{L,u}(\C)$.

We need convergence in the space of smooth forms to pass from the exactness of the individual Fourier terms to that of the theta series (\Cref{cor:thetaexact}), as well as estimates for pairing the two theta series in \Cref{prop:convergence}.

\begin{lemma}\label[lemma]{lem:thetaconv}
For every fixed $g_{i,\mathrm f}\in G(\A_{F,\mathrm f})$ and every continuous seminorm $p$ for the $C^\infty$ Fr\'echet topology on the space of smooth $(r,r)$-forms on $X_{L,u}(\C)$, the sum $\sum_{T_i}p(\Theta_{i,T_i,u}(g_i))$ converges absolutely and locally uniformly in $g_{i,\infty}$ and has polynomial growth in $1+\|g_{i,\infty}\|+\|g_{i,\infty}^{-1}\|$, with the matrix norm in the defining representation. For every right Lie algebra differential operator $\mathsf D$, the same assertions hold for
\[
 \sum_{T_i}p\bigl(\mathsf D \Theta_{i,T_i,u}(g_i)\bigr).
\]
In particular, the theta series converges in the $C^\infty$ topology, locally uniformly in $g_{i,\infty}$. It defines a smooth closed $(r,r)$-form on $X_{L,u}(\C)$ depending smoothly on $g_{i,\infty}$.
\end{lemma}
\begin{proof}
The convergence argument is parallel to that of \Cref{prop:fourierestimate}. Here, however, the required estimates follow directly from the Schwartz property of $\varphi_{i,u,\infty}$ and the formulas for the Weil representation, rather than from integration by parts.

By compactness of $X_{L,u}(\C)$, there are finitely many pairs $(C,h)$, with $C\subset\mathcal D_u$ compact and $h\in H[u](\A_{F,\mathrm f})$, such that the images of $C\times\{h\}$ cover $X_{L,u}(\C)$. For fixed $g_{i,\mathrm f}$ and each such $h$, the compact support of $(\omega_{\mathrm f}(g_{i,\mathrm f})\phi_i)(h^{-1}\cdot)$ restricts the rational tuples to a subset of a lattice $\Lambda\subset\prod_{w\mid\infty}V[u]_w^r$. The finite weights are bounded. We may take a common lattice for the finitely many choices of $h$.

On each chosen compact subset of $\mathcal D_u$, let $p$ be a $C^k$-seminorm on differential forms for some $k\geq0$. Such seminorms on the chosen charts control every continuous seminorm on the space of smooth forms on $X_{L,u}(\C)$. Fix a Euclidean norm $\|x\|$ on $\prod_{w\mid\infty}V[u]_w^r$. By the Schwartz estimates recalled in \Cref{sec:greencurrents}, for each nonnegative integer $N$ there are constants $C_{p,N}$ and $M$ such that
\begin{equation}\label{eq:theta-schwartz-estimate}
\begin{aligned}
 &p\bigl((\omega^{[u]}(g_{i,\infty})\varphi_{i,u,\infty})(x;\cdot)\bigr)\\
 &\qquad\leq C_{p,N}(1+\|x\|^2)^{-N}
 (1+\|g_{i,\infty}\|+\|g_{i,\infty}^{-1}\|)^M.
\end{aligned}
\end{equation}
Indeed, write $g_{i,\infty}=n(X_i)m(a_i)k_i$ and suppress the subscript $i$. The unipotent action is multiplication by a scalar of absolute value one, independent of $z$, so by the formulas for the Weil representation in \Cref{sec:local},
\begin{align*}
 p((\omega^{[u]}(g_\infty)\varphi_{i,u,\infty})(x;\cdot))
 &=\prod_{w\mid\infty}|\det a_w|_{E_w}^r p((\omega^{[u]}(k)\varphi_{i,u,\infty})(xa;\cdot))\\
 &\ll_{p,N}\prod_{w\mid\infty}|\det a_w|_{E_w}^r(1+\|xa\|^2)^{-N}\\
 &\le C_{p,N}\prod_{w\mid\infty}|\det a_w|_{E_w}^r(1+\|a^{-1}\|^2)^N(1+\|x\|^2)^{-N}.
\end{align*}
The Schwartz seminorms in the first inequality are bounded uniformly in $k$ by continuity of the Weil representation on the Schwartz space and compactness. Both $a$ and $(a^*)^{-1}$ are diagonal blocks of $g_\infty k^{-1}$ at each real place, so their norms are bounded by a constant times $\|g_\infty\|$. This proves \Cref{eq:theta-schwartz-estimate}.

Summing over the lattice and grouping the tuples according to their moment matrices, we obtain, for each continuous seminorm $p$ on the space of smooth forms on $X_{L,u}(\C)$,
\begin{equation}\label{eq:theta-lattice-estimate}
\begin{aligned}
 &\sum_{T_i\in\Herm_r(F)}p\bigl(\Theta_{i,T_i,u}(g_i)\bigr)\\
 &\qquad\leq C(1+\|g_{i,\infty}\|+\|g_{i,\infty}^{-1}\|)^M
 \sum_{x\in\Lambda}(1+\|x\|^2)^{-N}.
\end{aligned}
\end{equation}
Taking $N>dnr=2dr^2$, the lattice sum converges, since its real ambient dimension is $2dnr$. The majorant is uniform on compact subsets of $G(F_\infty)$, which proves absolute and locally uniform convergence in each seminorm and the asserted polynomial bound.

For a right Lie algebra differential operator $\mathsf D$, the same argument applies with $\varphi_{i,u,\infty}$ replaced by $d\omega^{[u]}(\mathsf D)\varphi_{i,u,\infty}$, which is again a Schwartz form. Since each summand is closed, convergence in the smooth topology gives a smooth closed $(r,r)$-form. The estimates for derivatives give smoothness in $g_i$.
\end{proof}

\begin{corollary}\label[corollary]{cor:theta-transformation}
The convergent theta series $g_i\mapsto\Theta_{i,u}(g_i)$ is automorphic, right $K$-invariant and transforms under $\prod_{w\mid\infty}K_{r,w}$ by $\kappa_r^r$.
\end{corollary}
\begin{proof}
By \Cref{lem:thetaconv}, the theta series converges in the smooth topology. Automorphy follows from the Weil theta transformation law, right $K$-invariance from \Cref{lem:schwartz}(iv), and the archimedean character from \cite[(2.5.18)]{GS}.
\end{proof}

\paragraph{Fourier expansion.}
For $g_{i,\mathrm f}\in\mathcal C$, the terms $\Theta_{i,T_i,u}(g_i)$ with singular $T_i$ vanish by \Cref{lem:disjoint}. By \Cref{lem:thetaconv},
\[
 \Theta_{i,u}(g_i)=\sum_{T_i\in\Herm_r^\circ(F)}\Theta_{i,T_i,u}(g_i).
\]
For $g_{i,\mathrm f}\in\mathcal C$ and $g_{i,\infty}=n(X_i)m(a_i)$, with the classical coordinates of \Cref{eq:classical-coordinates}, put
\[
 c_{T_i}(g_{i,\infty})=
 \left(\prod_{w\mid\infty}(\det Y_{i,w})^{n/2}\right)q^{T_i}(\tau_i).
\]
For $T(x)=T_i$, we have $\tr T(x_w a_{i,w})=\tr(T_{i,w}Y_{i,w})$ at each real place $w$. Hence the formulas for the Weil representation in \Cref{sec:local}, the positive Gaussians at $w\ne u$ and \Cref{eq:KM-normalization} at $u$ give
\[
\begin{aligned}
 &(\omega^{[u]}(g_i)\varphi_{i,u})(h^{-1}x;z)\\
 &\qquad=c_{T_i}(g_{i,\infty})(\omega_{\mathrm f}(g_{i,\mathrm f})\phi_i)(h^{-1}x)\varphi^o(x_u a_{i,u})[2r].
\end{aligned}
\]
Summing over $x\in V[u]^r$ with $T(x)=T_i$ and using \Cref{eq:smooth-green-form}, we obtain
\begin{equation}\label{eq:theta-smooth-form}
 \Theta_{i,T_i,u}(g_i)=c_{T_i}(g_{i,\infty})\xi_{i,T_i,u}(Y_i;g_{i,\mathrm f})
 \qquad(T_i\in\Herm_r^\circ(F)).
\end{equation}

\begin{corollary}\label[corollary]{cor:thetaexact}
For every $g_{i,\mathrm f}\in\mathcal C$ and $T_i\in\Herm_r^\circ(F)$ the form $\xi_{i,T_i,u}(Y_i;g_{i,\mathrm f})$ is exact. For $g_{i,\mathrm f}\in\mathcal C$ and $T_i\in\Herm_r(F)$, the form $\Theta_{i,T_i,u}(g_i)$ is exact. The theta series $\Theta_{i,u}(g_i)$ takes values in smooth exact $(r,r)$-forms.
\end{corollary}
\begin{proof}
By \Cref{cor:modified-data} and \Cref{eq:greeneq},
\[
 [\xi_{i,T_i,u}(Y_i;g_{i,\mathrm f})]
 =[\delta_{Z_{i,T_i,u}(g_{i,\mathrm f})}]=0
\]
in de Rham cohomology, computed using currents. The inclusion of smooth forms into currents induces an isomorphism on de Rham cohomology, so $\xi_{i,T_i,u}(Y_i;g_{i,\mathrm f})$ is exact. By \Cref{eq:theta-smooth-form}, $\Theta_{i,T_i,u}(g_i)$ is exact for nonsingular $T_i$ when $g_{i,\infty}=n(X_i)m(a_i)$, and by \Cref{lem:disjoint}(i) it vanishes for singular $T_i$. By \Cref{lem:thetaconv}, the sum over $T_i$ converges in the smooth topology, in which the space of smooth exact forms is closed by Hodge theory. Thus $\Theta_{i,u}(g_i)$ is exact for these $g_i$. The right archimedean transformation law of \Cref{cor:theta-transformation} holds also for each $\Theta_{i,T_i,u}$ by its defining sum, so the assertion for these forms extends to arbitrary $g_{i,\infty}$ with $g_{i,\mathrm f}\in\mathcal C$. Automorphy and right $K$-invariance of the full theta series extend its exactness to every $g_i\in G(\A_F)$.
\end{proof}

\paragraph{Vanishing of the theta lift.}
\begin{lemma}\label[lemma]{lem:thetazero}
For each $i=1,2$ and $u\mid\infty$, the integral below converges absolutely in every continuous seminorm on the space of smooth forms, and
\begin{equation}\label{eq:thetabzero}
 \int_{[G]}\overline{f(g)}\Theta_{i,u}(g)\,dg=0.
\end{equation}
\end{lemma}
\begin{proof}
By reduction theory, a fundamental domain for $[G]$ may be taken in a finite union of Siegel sets with $g_{\mathrm f}\in\mathcal C K$. By \Cref{lem:thetaconv,cor:theta-transformation}, every continuous seminorm of $\Theta_{i,u}(g)$ has a polynomial bound there. The rapid decay of $f$ on Siegel sets (\cite[Theorems~2.23--2.24]{MillerSchmid}) gives the asserted absolute convergence.

The vanishing follows from the local theta dichotomy at $u$. By the choice of $V_u$ in \Cref{sec:globaldata}, the local theta lift of $\pi_u$ to $U(V_u)$ is nonzero. Since $V_u$ and $V[u]_u$ have signatures $(n,0)$ and $(n-1,1)$, respectively, the local theta lift of $\pi_u$ to $U(V[u]_u)$ vanishes by the equal-rank theta correspondence for real unitary groups \cite{Paul}. Consequently, the global theta lift of $f$ to $H[u]$ vanishes for every Schwartz function.

To apply this fact, fix $z\in\mathcal D_u$, $h\in H[u](\A_{F,\mathrm f})$, and a linear functional $\lambda$ on the space of $(r,r)$-forms at $z$. The function
\[
 \psi_{i,z,\lambda}(x)=\lambda\bigl(\varphi_{i,u}(x;z)\bigr)
\]
is a scalar Schwartz function. Writing $\theta(g,h';\psi)$ for the scalar theta kernel associated to $\psi\in\mathcal S(V[u](\A_F)^r)$, we have
\[
 \begin{aligned}
 &\lambda\left(\int_{[G]}\overline{f(g)}\Theta_{i,u}(g;z,h)\,dg\right)\\
 &\qquad=\int_{[G]}\overline{f(g)}\theta(g,(1,h);\psi_{i,z,\lambda})\,dg\\
 &\qquad=0,
 \end{aligned}
\]
since the last integral is the global theta lift of $f$ evaluated at $(1,h)\in H[u](\A_F)$, with identity archimedean component. As $z,h,\lambda$ are arbitrary, this proves \Cref{eq:thetabzero}.
\end{proof}

\subsection{The archimedean Siegel--Weil formula}\label{sec:aswnorm}
We apply the archimedean Siegel--Weil formula of Garc\'ia--Sankaran to the Green currents of \Cref{sec:greencurrents}, and then use their star-product formula to sum over the matrices with given diagonal blocks.

\paragraph{Global Fourier coefficients.}
Take $g_{i,\mathrm f}\in\mathcal C$ as in \Cref{sec:globaldata} and $g_{i,\infty}=n(X_i)m(a_i)$ as in \Cref{eq:classical-coordinates}.
\begin{lemma}\label[lemma]{lem:archsupport}
If $T\in\Herm_n^\circ(F)$, $\Diff(T,V)=\{u\}$ and $E'_T(0,g,\Phi)\ne0$, then $T_u$ has signature $(n-1,1)$ and $T$ is positive definite at every other real place. Moreover $T$ is represented by a basis of $V[u]$.
\end{lemma}
\begin{proof}
By \Cref{prop:discrepancy}, $W'_{T,u}(0,g_u,\Phi_u)$ is nonzero. By \cite[Proposition~4.5(1)]{LiuI}, the order of vanishing of the real Whittaker function is at least the number of negative eigenvalues of $T_u$. Since $T_u$ is nonsingular and is not represented by the positive definite $V_u$, it has exactly one negative eigenvalue. At every $v\ne u$, the equality $\Diff(T,V)=\{u\}$ gives representation by $V_v$. The local-global principle for Hermitian spaces thus identifies the space with Gram matrix $T$ with $V[u]$.
\end{proof}

Let $\Omega_u=c_1(\mathcal E)$ be the first Chern form of the tautological line bundle with the metric of \Cref{sec:greencurrents}, descended to $X_{L,u}(\C)$. By \cite[(5.3.1) and the discussion following it]{GS}, the degree $\int_{X_{L,u}(\C)}\Omega_u^{n-1}$ is a positive rational number independent of $u$. Put
\begin{equation}\label{eq:wL}
 w_L=\left(\int_{X_{L,u}(\C)}\Omega_u^{n-1}\right)^{-1}\in\Q_{>0}.
\end{equation}

Put $Y=(\operatorname{diag}(Y_{1,w},Y_{2,w}))_{w\mid\infty}$ and
\[
 \Psi_{\mathrm f}=(\omega_{\mathrm f}(g_{1,\mathrm f})\phi_1)\otimes\overline{\omega_{\mathrm f}(g_{2,\mathrm f})\phi_2}.
\]

The archimedean Siegel--Weil formula of Garc\'ia--Sankaran is stated in classical coordinates. To obtain the adelic Fourier coefficient, we replace the finite Schwartz function by $\Psi_{\mathrm f}$ and multiply by
\[
 \prod_{w\mid\infty}(\det Y_{1,w}\det Y_{2,w})^{n/2}.
\] Together with the Fourier exponential, this gives the factors $c_{T_1}(g_{1,\infty})\overline{c_{T_2}(g_{2,\infty})}$, where $c_{T_i}(g_{i,\infty})$ is defined in \Cref{sec:thetaforms} (Fourier expansion).

\begin{lemma}[Garc\'ia--Sankaran]\label[lemma]{lem:fullasw}
For $T\in\Herm_n(F)$ represented by a basis of $V[u]$, one has $\Diff(T,V)=\{u\}$ and
\begin{equation}\label{eq:fullasw}
 E'_T(0,\iota(g_1,g_2),\Phi)
 =w_L c_{T_1}(g_{1,\infty})\overline{c_{T_2}(g_{2,\infty})}
 \int_{X_{L,u}}\mathfrak g_{T,u}(Y;\Psi_{\mathrm f}).
\end{equation}
\end{lemma}
\begin{proof}
The localizations of $V[u]$ give $\Diff(T,V)=\{u\}$. Apply \cite[(1.1.19), Theorem~5.3.1]{GS} with genus and dimension $n$, $p=n-1$ and $s_0=0$. Since $V[u]$ is anisotropic and $T$ is nonsingular and not totally positive definite, the formula applies. Its factor $(-1)^n\kappa_0/2$ is one, and only the component $X_{L,u}$ contributes by the signature of $T_u$. With trivial splitting character and additive character $\psi_F$, the Gaussian, normalized induction and Fourier measure agree with ours by \cite[(5.1.10)--(5.1.14), (5.3.7)]{GS} and \Cref{sec:local,sec:fourier}. As in \Cref{sec:greencurrents}, we translate the Hermitian convention by conjugating the moment matrix and the Siegel coordinates. This preserves the trace and determinant factors. At the finite places, the Siegel--Weil section attached to $\Psi_{\mathrm f}$ at zero is the right translate by $\iota(g_{1,\mathrm f},g_{2,\mathrm f})$ of the section attached to $\phi_1\otimes\bar\phi_2$; derivatives of the finite sections do not contribute since the Whittaker value at $u$ vanishes at zero. Thus by \Cref{eq:Wproduct}, the classical archimedean derivative of \cite[(1.1.19)]{GS} gives our adelic coefficient after multiplication by $\prod_{w\mid\infty}(\det Y_{1,w}\det Y_{2,w})^{n/2}$. Together with the classical Fourier exponential, this is $c_{T_1}(g_{1,\infty})\overline{c_{T_2}(g_{2,\infty})}$. The volume factor is \Cref{eq:wL}, giving \Cref{eq:fullasw}.
\end{proof}

\paragraph{The star product.}
Let $Z_1,Z_2$ be disjoint cycles of codimension $r$ on a compact K\"ahler manifold $X$ of dimension $2r-1$, with Green currents $\mathfrak g_i$ smooth away from $|Z_i|$ and satisfying $\ddc \mathfrak g_i+\delta_{Z_i}=\xi_i$ for smooth $(r,r)$-forms $\xi_i$. For a cycle $Z=\sum_j a_j Z_j$ with complex coefficients, put $\bar Z=\sum_j\bar a_j Z_j$. We put
\begin{equation}\label{eq:star-pairing}
\begin{aligned}
 I(\mathfrak g_1,\mathfrak g_2)
 &=\frac12\int_X\mathfrak g_1*\overline{\mathfrak g_2}\\
 &=\frac12\int_X
 (\mathfrak g_1\wedge\delta_{\bar Z_2}+\xi_1\wedge\overline{\mathfrak g_2}).
\end{aligned}
\end{equation}
On $X_{L,u}$, for $T_1,T_2\in\Herm_r^\circ(F)$ put
\[
 I_{T_1,T_2,u}(Y_1,Y_2;g_{1,\mathrm f},g_{2,\mathrm f})
 =I(\mathfrak g^{\mathrm{KM}}_{1,T_1,u}(Y_1;g_{1,\mathrm f}),\mathfrak g^{\mathrm{KM}}_{2,T_2,u}(Y_2;g_{2,\mathrm f})).
\]
Set $I_{T_1,T_2,u}=0$ if either diagonal index is singular.

\begin{proposition}\label[proposition]{prop:asw}
For $g_{i,\mathrm f}\in\mathcal C$, the $(T_1,T_2)$-Fourier coefficient of $E'_u(0,\iota(g_1,g_2),\Phi)$ is
\begin{equation}\label{eq:allASW}
 2w_L c_{T_1}(g_{1,\infty})\overline{c_{T_2}(g_{2,\infty})}
 I_{T_1,T_2,u}(Y_1,Y_2;g_{1,\mathrm f},g_{2,\mathrm f}).
\end{equation}
The formula also holds for nonsingular $T_1,T_2$ that are not both totally positive definite, in which case at least one of the corresponding cycles is zero. The coefficient vanishes if either diagonal index is singular.
\end{proposition}
\begin{proof}
By \Cref{cor:fourierconv,lem:archsupport}, the coefficient in the statement is the sum of the $E'_T(0,g,\Phi)$ over the matrices represented by bases of $V[u]$ with diagonal blocks $T_1,T_2$. Each summand is given by \Cref{eq:fullasw}. For nonsingular diagonal blocks, the star-product formula of \cite[Theorem~4.5.1]{GS} identifies the sum of the corresponding Green currents with the star product modulo $\partial$- and $\bar\partial$-exact currents. The proper-intersection hypothesis holds by \Cref{lem:disjoint}, also when a cycle is empty, and \Cref{lem:schwartz}(ii) ensures that every tuple with nonzero finite weight is a basis, so no singular full moment matrices occur. Integrating and using \Cref{eq:star-pairing} gives \Cref{eq:allASW}. If either diagonal block is singular, \Cref{lem:disjoint}(i) excludes every contributing tuple, so the Fourier coefficient vanishes.
\end{proof}

\section{A holomorphic modification of the Eisenstein series}\label{sec:tails}
In \Cref{sec:data}, we expressed the archimedean contribution to the differentiated Eisenstein series in terms of star products of Kudla--Millson Green currents. In this section, we replace these contributions by the corresponding archimedean heights while preserving automorphy and the cuspidal pairing. We first establish a comparison formula on a general compact K\"ahler manifold.

\subsection{Green currents and archimedean heights}\label{sec:heightpairing}

Let $X$ be a compact K\"ahler manifold of dimension $2r-1$, and let $I$ be the pairing in \Cref{eq:star-pairing}. For disjoint homologically trivial cycles $Z_1,Z_2$ of codimension $r$ on $X$, define the archimedean height as in \cite[\S10]{LL} by
\begin{equation}\label{eq:heightdef}
 h_X(Z_1,Z_2)=I(\mathfrak g_1^{\mathrm{har}},\mathfrak g_2^{\mathrm{har}})
 =\frac12\int_X\mathfrak g_1^{\mathrm{har}}\wedge\delta_{\bar Z_2},
\end{equation}
where $\mathfrak g_i^{\mathrm{har}}$ are admissible (harmonic) Green currents, smooth away from $|Z_i|$ and satisfying $\ddc\mathfrak g_i^{\mathrm{har}}=-\delta_{Z_i}$. The value is independent of the choice of harmonic Green current by the $\partial\bar\partial$-lemma and homological triviality of the second cycle. In particular either zero cycle gives height zero.

\begin{lemma}\label[lemma]{lem:ddcinverse}
Let $X$ be a compact K\"ahler manifold of dimension $2r-1$. There is a linear right inverse $\mathcal R$ to $\ddc$ on the space of smooth exact $(r,r)$-forms, with values in smooth $(r-1,r-1)$-forms. It is continuous in the $C^\infty$ topology and bounded in the $L^2$ norms.
\end{lemma}
\begin{proof}
Fix a K\"ahler metric. By the standard proof of the $\partial\bar\partial$-lemma (\cite[Chapter~VI, \S8]{Demailly}), one may take
\[
 \mathcal R=2\pi i\,\partial^*G_\partial\bar\partial^*G_{\bar\partial},
\]
where $G_\partial$ and $G_{\bar\partial}$ are the elliptic Green operators. Elliptic regularity (\cite[Chapter~VI, \S2]{Demailly}) gives boundedness from $H^k$ to $H^{k+2}$ for every $k\ge0$, hence the asserted $L^2$ boundedness and $C^\infty$ continuity.
\end{proof}

Fix a right inverse $\mathcal R$ as in \Cref{lem:ddcinverse}. For smooth exact $(r,r)$-forms define the sesquilinear pairing
\begin{equation}\label{eq:B}
 B(A,A')=\frac12\int_X A\wedge\overline{\mathcal R A'}.
\end{equation}
\begin{lemma}\label[lemma]{lem:B}
The pairing $B$ is independent of the right inverse $\mathcal R$. There is a constant $C_X$ such that
\begin{equation}\label{eq:L2}
 |B(A,A')|\le C_X\|A\|_{L^2}\|A'\|_{L^2}.
\end{equation}
\end{lemma}
\begin{proof}
Let $\mathcal R_1$ and $\mathcal R_2$ be two right inverses as in \Cref{lem:ddcinverse}. Since $\ddc(\mathcal R_1-\mathcal R_2)A'=0$, integration by parts gives
\begin{align*}
 \int_X A\wedge\overline{(\mathcal R_1-\mathcal R_2)A'}
 &=\int_X \ddc(\mathcal R_1 A)\wedge\overline{(\mathcal R_1-\mathcal R_2)A'}\\
 &=\int_X \mathcal R_1 A\wedge\overline{\ddc(\mathcal R_1-\mathcal R_2)A'}=0.
\end{align*}
Hence $B$ is independent of the choice of $\mathcal R$. Since the Hodge star is an isometry, the Cauchy--Schwarz inequality and \Cref{lem:ddcinverse} give
\begin{align*}
 2|B(A,A')|&=|\langle A,*\mathcal R A'\rangle_{L^2}|\\
 &\le\|A\|_{L^2}\|\mathcal R A'\|_{L^2}
 \le 2C_X\|A\|_{L^2}\|A'\|_{L^2}.
\end{align*}
\end{proof}

\begin{proposition}\label[proposition]{prop:smooth}
Let $Z_1,Z_2$ be disjoint homologically trivial cycles of codimension $r$ on the compact K\"ahler manifold $X$ of dimension $2r-1$, and let $\mathfrak g_i$ be Green currents smooth away from $|Z_i|$ satisfying $\ddc \mathfrak g_i+\delta_{Z_i}=\xi_i$ with smooth $(r,r)$-forms $\xi_i$. Then
\begin{equation}\label{eq:tails}
 I(\mathfrak g_1,\mathfrak g_2)-h_X(Z_1,Z_2)=B(\xi_1,\xi_2).
\end{equation}
\end{proposition}
\begin{proof}
The forms $\xi_i$ are exact by homological triviality and the Green-current equations. Put $\alpha_i=\mathcal R\xi_i$. Then $\mathfrak g_i^{\mathrm{har}}=\mathfrak g_i-\alpha_i$ is a harmonic Green current for $Z_i$. Using the Green equation of the second cycle and integrating by parts gives
\begin{align*}
 2(I-h_X)
 &=\int_X\alpha_1\wedge\delta_{\bar Z_2}+\int_X\xi_1\wedge\overline{\mathfrak g_2}\\
 &=\int_X\alpha_1\wedge(\bar\xi_2-\ddc\overline{\mathfrak g_2})
       +\int_X\ddc\alpha_1\wedge\overline{\mathfrak g_2}\\
 &=\int_X\alpha_1\wedge\bar\xi_2
  =\int_X\xi_1\wedge\overline{\mathcal R\xi_2}.
\end{align*}
All integrations by parts involving currents are valid since the currents are paired with smooth forms.
\end{proof}

\begin{remark}
The calculation in this proof is essentially the same as that in the proof of \cite[Proposition~10.1]{LL}. See also the product rules for Green currents in \cite[\S\S4.2.10--4.2.11]{GilletSoule}.
\end{remark}

\subsection{A holomorphic modification}\label{sec:holomorphicity}
We apply the pairing \eqref{eq:B} to the Kudla--Millson theta series.

\paragraph{Pairing of theta forms.}
By \Cref{cor:thetaexact}, $\Theta_{i,u}(g_i)$ is a smooth exact $(r,r)$-form on $X_{L,u}(\C)$. Write $B_u$ for the pairing \Cref{eq:B} on $X_{L,u}$. Define
\begin{equation}\label{eq:J}
 \mathcal J_u(g_1,g_2;\Phi_{\mathrm f})=B_u(\Theta_{1,u}(g_1),\Theta_{2,u}(g_2)).
\end{equation}
By the linearity of the theta series in the Schwartz functions and the sesquilinearity of $B_u$, the pairing depends linearly on $\Phi_{\mathrm f}=\phi_1\otimes\overline{\phi_2}$.
\begin{proposition}\label[proposition]{prop:convergence}
The function $\mathcal J_u(\cdot,\cdot;\Phi_{\mathrm f})$ is smooth, automorphic, and of moderate growth in both variables. It is right $K\times K$-invariant and transforms on the right by $\kappa_r^r$ and $\overline{\kappa_r^r}$ under $\prod_{w\mid\infty}K_{r,w}$ in the first and second variables, respectively.

For $g_{i,\mathrm f}\in\mathcal C$, the Fourier expansion
\[
 \mathcal J_u(g_1,g_2;\Phi_{\mathrm f})=\sum_{T_1,T_2}B_u\bigl(\Theta_{1,T_1,u}(g_1),\Theta_{2,T_2,u}(g_2)\bigr)
\]
converges absolutely and locally uniformly.
\end{proposition}
\begin{proof}
By \Cref{lem:thetaconv,cor:thetaexact}, each $\Theta_{i,T_i,u}(g_i)$ is a well-defined smooth exact form. Its derivatives in $g_i$ are also exact, since the space of smooth exact forms is closed. Moreover, for every right Lie algebra differential operator $\mathsf D_i$, the sum
\[
 S_i(g_i):=\sum_{T_i}\|\mathsf D_i\Theta_{i,T_i,u}(g_i)\|_{L^2}
\]
converges locally uniformly and has polynomial growth in $1+\|g_{i,\infty}\|+\|g_{i,\infty}^{-1}\|$. By \Cref{eq:L2},
\begin{equation*}
\begin{aligned}
 &\sum_{T_1,T_2}\big|B_u(\mathsf D_1\Theta_{1,T_1,u}(g_1),\mathsf D_2\Theta_{2,T_2,u}(g_2))\big|\\
 &\qquad\le C_{X_{L,u}}S_1(g_1)S_2(g_2).
\end{aligned}
\end{equation*}
By the same estimate for the tails, the double sum converges absolutely and locally uniformly. Taking $\mathsf D_1=\mathsf D_2=1$ gives the asserted Fourier expansion: by continuity of $B_u$ and the Fourier expansions of the theta forms, its sum equals $\mathcal J_u(g_1,g_2;\Phi_{\mathrm f})$. Taking arbitrary $\mathsf D_1,\mathsf D_2$ gives smoothness and moderate growth. Automorphy and the right transformation laws follow from \Cref{cor:theta-transformation} and the sesquilinearity of $B_u$.
\end{proof}

\paragraph{Modification of the differentiated Eisenstein series.}
To replace the star-product integrals by archimedean heights, put
\begin{equation}\label{eq:kernel}
 \widetilde E(g_1,g_2;\Phi)=E'(0,\iota(g_1,g_2),\Phi)-2w_L\sum_{u\mid\infty}\mathcal J_u(g_1,g_2;\Phi_{\mathrm f}).
\end{equation}
For fixed $g_{i,\mathrm f}\in\mathcal C$, using the coordinates of \Cref{eq:classical-coordinates} in each variable, put
\[
 \widetilde E_{g_{1,\mathrm f},g_{2,\mathrm f}}(\tau_1,\tau_2;\Phi)
 =\frac{\widetilde E(g_1,g_2;\Phi)}{\prod_{i=1,2}\prod_{w\mid\infty}(\det Y_{i,w})^{n/2}}.
\]
The expression is independent of the choices of $a_i$ by \Cref{lem:eis-invariance,prop:convergence} and the triviality of $\kappa_{r,w}^r$ on $K_{r,w}\cap M(F_w)$.

By \Cref{lem:disjoint,cor:modified-data}, for such $g_{i,\mathrm f}$, the cycles $Z_{1,T_1,u}(g_{1,\mathrm f})$ and $Z_{2,T_2,u}(g_{2,\mathrm f})$ are disjoint and homologically trivial.

\begin{theorem}\label{thm:kernel}
\begin{enumerate}[label=(\roman*)]
 \item The function $\widetilde E(\cdot,\cdot;\Phi)$ is automorphic of moderate growth, right $K\times K$-invariant, and transforms on the right by $\kappa_r^r$ and $\overline{\kappa_r^r}$ under $\prod_{w\mid\infty}K_{r,w}$ in the first and second variables, respectively.
 \item For $g_{i,\mathrm f}\in\mathcal C$, the associated classical function has the Fourier expansion
 \begin{equation}\label{eq:kernel-expansion}
 \begin{aligned}
 &\widetilde E_{g_{1,\mathrm f},g_{2,\mathrm f}}(\tau_1,\tau_2;\Phi)\\
 &\quad=\sum_{T_1,T_2>0}b(T_1,T_2;g_{1,\mathrm f},g_{2,\mathrm f})
 q^{T_1}(\tau_1)\overline{q^{T_2}(\tau_2)},
 \end{aligned}
 \end{equation}
 where
\begin{equation}\label{eq:classcoeff}
\begin{aligned}
 b(T_1,T_2;g_{1,\mathrm f},g_{2,\mathrm f})
 &=a_{\mathrm{fin}}(T_1,T_2;g_{1,\mathrm f},g_{2,\mathrm f})\\
 &\quad+2w_L\sum_{u\mid\infty}h_{X_{L,u}}(Z_{1,T_1,u}(g_{1,\mathrm f}),Z_{2,T_2,u}(g_{2,\mathrm f})).
\end{aligned}
\end{equation}
 The series converges absolutely and locally uniformly.
 \item The function in \Cref{eq:kernel-expansion} is holomorphic in $\tau_1$ and antiholomorphic in $\tau_2$. Together with (i), this gives
 \[
  \widetilde E(\cdot,\cdot;\Phi)\in M(K)\otimes\overline{M(K)}.
 \]
\end{enumerate}
\end{theorem}
\begin{proof}
(i) Automorphy follows from that of the Eisenstein series and \Cref{prop:convergence}. The right transformation laws follow from \Cref{lem:eis-invariance,prop:convergence}, and moderate growth from \Cref{cor:fourierconv,prop:convergence}.

(ii) Fix $g_{i,\mathrm f}\in\mathcal C$ and $u\mid\infty$. By \Cref{prop:asw,prop:convergence,eq:theta-smooth-form}, for nonsingular $T_1,T_2$ the $(T_1,T_2)$-Fourier coefficient of $E'_u(0,g,\Phi)-2w_L\mathcal J_u(g_1,g_2;\Phi_{\mathrm f})$ is
\[
 \begin{aligned}
 &2w_L c_{T_1}(g_{1,\infty})\overline{c_{T_2}(g_{2,\infty})}\\
 &\quad\cdot\left(I(\mathfrak g^{\mathrm{KM}}_{1,T_1,u},\mathfrak g^{\mathrm{KM}}_{2,T_2,u})-B_u(\xi_{1,T_1,u},\xi_{2,T_2,u})\right),
 \end{aligned}
\]
where we suppress the arguments $Y_i$ and $g_{i,\mathrm f}$ of the Green currents and the smooth forms. By \Cref{prop:smooth}, the expression in parentheses equals
\[
 h_{X_{L,u}}(Z_{1,T_1,u}(g_{1,\mathrm f}),Z_{2,T_2,u}(g_{2,\mathrm f})).
\]
The height vanishes if either nonsingular diagonal block is not totally positive definite, since the corresponding cycle is zero. If either diagonal block is singular, the corresponding Fourier coefficients of $E'_u$ and $\mathcal J_u(\cdot,\cdot;\Phi_{\mathrm f})$ both vanish by \Cref{prop:asw,lem:disjoint} and the expansion in \Cref{prop:convergence}.

By \Cref{eq:decomp} and the definition \Cref{eq:kernel}, we have
\[
 \widetilde E(g_1,g_2;\Phi)=E'_{\mathrm{fin}}(0,g,\Phi)
 +\sum_{u\mid\infty}\bigl(E'_u(0,g,\Phi)-2w_L\mathcal J_u(g_1,g_2;\Phi_{\mathrm f})\bigr).
\]
Combining the preceding calculation with \Cref{cor:finite} gives
\[
 \widetilde E(g_1,g_2;\Phi)
 =\sum_{T_1,T_2>0} b(T_1,T_2;g_{1,\mathrm f},g_{2,\mathrm f})
 c_{T_1}(g_{1,\infty})\overline{c_{T_2}(g_{2,\infty})},
\]
with $b$ as in \eqref{eq:classcoeff}. By the definition of $c_{T_i}(g_{i,\infty})$ in \Cref{sec:thetaforms},
\[
 \frac{c_{T_1}(g_{1,\infty})\overline{c_{T_2}(g_{2,\infty})}}
 {\prod_{i=1,2}\prod_{w\mid\infty}(\det Y_{i,w})^{n/2}}
 =q^{T_1}(\tau_1)\overline{q^{T_2}(\tau_2)}.
\]
This gives \Cref{eq:kernel-expansion}. Absolute and locally uniform convergence follows from \Cref{cor:decomp,prop:convergence} by grouping the summands by $(T_1,T_2)$; division by the determinant factor preserves local uniform convergence on the classical domain, as in the proof of \Cref{cor:finite}.

(iii) By the locally uniform convergence of \Cref{eq:kernel-expansion}, for every $g_{1,\mathrm f},g_{2,\mathrm f}\in\mathcal C$ the associated classical function is holomorphic in $\tau_1$ and antiholomorphic in $\tau_2$. Since $\mathcal C$ represents $G(F)\backslash G(\A_{F,\mathrm f})/K$, automorphy and right $K\times K$-invariance extend these properties to arbitrary finite components (the archimedean action on classical functions preserves holomorphy or antiholomorphy with the corresponding weight). Together with (i), this gives
\[
 \widetilde E(\cdot,g_2;\Phi)\in M(K),\qquad
 \widetilde E(g_1,\cdot;\Phi)\in\overline{M(K)}
\]
for every $g_1,g_2\in G(\A_F)$. Since $M(K)$ is finite-dimensional, we can choose points $h_1,\ldots,h_m\in G(\A_F)$, with $m=\dim M(K)$, such that evaluation at these points gives an isomorphism $M(K)\simeq\C^m$. Expanding $\widetilde E(\cdot,g_2;\Phi)$ in a basis of $M(K)$, the resulting coefficient functions of $g_2$ are fixed linear combinations of the functions $\widetilde E(h_j,g_2;\Phi)$, and hence belong to $\overline{M(K)}$. Therefore $\widetilde E(\cdot,\cdot;\Phi)\in M(K)\otimes\overline{M(K)}$.
\end{proof}

By the vanishing of the theta lift in \Cref{lem:thetazero}, replacing the differentiated Eisenstein series by $\widetilde E(\cdot,\cdot;\Phi)$ does not change the integral in the second variable.

\begin{lemma}\label[lemma]{lem:orth}
Put
\[
 F_f(g_1)=\int_{[G]}\widetilde E(g_1,g_2;\Phi)f(g_2)\,dg_2.
\]
Then
\[
 F_f(g_1)=\int_{[G]}E'(0,\iota(g_1,g_2),\Phi)f(g_2)\,dg_2
\]
and $F_f\in\pi\cap S(K)$.
\end{lemma}
\begin{proof}
By \Cref{lem:thetazero}, the integral of $\Theta_{2,u}$ against $\bar f$ converges absolutely in $L^2$ and vanishes. Continuity and sesquilinearity of $B_u$ give, for every $g_1$,
\[
 \int_{[G]}\mathcal J_u(g_1,g_2;\Phi_{\mathrm f})f(g_2)\,dg_2
 = B_u\left(\Theta_{1,u}(g_1),\int_{[G]}\overline{f(g_2)}\Theta_{2,u}(g_2)\,dg_2\right)=0.
\]
The definition of $\widetilde E(\cdot,\cdot;\Phi)$ gives the asserted equality, and \Cref{lem:doubling-pullback} gives $F_f\in\pi\cap S(K)$.
\end{proof}

\paragraph{Comparison with Li--Liu.}
In \cite[Proposition~10.1, (10.7)--(10.8)]{LL}, the comparison of the two Green-current integrals is made for a fixed totally positive definite $T_2$, after summation over totally positive definite $T_1$ and integration against a cusp form in the first variable on a Siegel fundamental domain. In our notation, with the Fourier indices allowed in \Cref{prop:convergence}, the corresponding vanishing is
\[
 \int_{[G]}\overline{f(g_1)}
 \sum_{T_1\in\Herm_r(F)}
 B_u\bigl(\Theta_{1,T_1,u}(g_1),\Theta_{2,T_2,u}(g_2)\bigr)\,dg_1=0
\]
for every fixed $T_2$ and $g_2$ with $g_{2,\mathrm f}\in\mathcal C$. This follows from \Cref{lem:thetazero} and the continuity of $B_u$, just as in the proof of \Cref{lem:orth}. Such a comparison with one Fourier index fixed suffices for the arithmetic inner product formula, as explained in \cite[Remark~10.2]{LL}.

For the period calculation, we need the convergence of the double generating series $\mathcal J_u(g_1,g_2;\Phi_{\mathrm f})$ before cuspidal integration in either variable. This is provided by \Cref{prop:convergence}, using the estimate \eqref{eq:L2} and \Cref{lem:thetaconv}.

\section{Archimedean heights and periods}\label{sec:height}
We use Hain's Hodge-theoretic interpretation of archimedean heights \cite[\S3.3]{Hain} to express them as periods. Throughout this section, let $X/\overline{\Q}$ be smooth projective of dimension $2r-1$. We write $H^j(-,\Q)$ and $H^j(-,\C)$ for Betti cohomology of the complex points and use the de Rham--Betti comparison to regard algebraic de Rham classes over $\C$ as complex cohomology classes.

\subsection{Statement of the result}
Choose a $\overline{\Q}$-basis $\omega_1,\ldots,\omega_h$ of $F^rH_{\mathrm{dR}}^{2r-1}(X/\overline{\Q})$ and a rational basis $\gamma_1,\ldots,\gamma_{2h}$ of $H_{2r-1}(X(\C),\Q)$, where the dimension $2h$ follows from the Hodge decomposition. Put
\begin{equation}\label{eq:delta}
 P_X=\left(\int_{\gamma_j}\omega_i\right)_{j,i},\qquad
 \Delta_X=\det\bigl(\operatorname{Re}P_X\mid-\operatorname{Im}P_X\bigr).
\end{equation}
The determinant $\Delta_X$ of the real period matrix is well-defined up to a nonzero real algebraic factor.
For $\xi=\sum_{i=1}^h(x_i+iy_i)\omega_i\in F^rH^{2r-1}(X,\C)$ with $x,y\in\R^h$, the definition of $P_X$ in \Cref{eq:delta} gives
\begin{equation}\label{eq:realpart}
 \Bigl(\operatorname{Re}\int_{\gamma_j}\xi\Bigr)_{j=1}^{2h}
 =\bigl(\operatorname{Re}P_X\mid-\operatorname{Im}P_X\bigr)\begin{pmatrix}x\\ y\end{pmatrix}.
\end{equation}

\begin{lemma}\label[lemma]{lem:perioddet}
The real-part map $F^rH^{2r-1}(X,\C)\to H^{2r-1}(X,\R)$, $\xi\mapsto\frac12(\xi+\bar\xi)$, is an isomorphism of real vector spaces. Consequently the matrix in \Cref{eq:realpart} is invertible, and $\Delta_X$ is a nonzero real period.
\end{lemma}
\begin{proof}
The Hodge decomposition in odd degree gives
\[
 H^{2r-1}(X,\C)=F^rH^{2r-1}(X,\C)\oplus
 \overline{F^rH^{2r-1}(X,\C)}.
\]
Thus the real-part map is injective, and both sides have real dimension $2h$. Its matrix in the chosen bases is the one in \Cref{eq:realpart}. Since $\Pper$ is stable under complex conjugation, the entries of the matrix are periods. Hence its determinant $\Delta_X$ is a period.
\end{proof}

\begin{proposition}\label[proposition]{prop:height}
For disjoint homologically trivial codimension-$r$ cycles $Z,Y$ on $X$ with coefficients in $\overline{\Q}$, one has
\begin{equation}\label{eq:heightperiod}
 (2\pi)^{r-1}\Delta_X\,h_X(Z,Y)\in\Pper.
\end{equation}
In particular the denominator depends only on the de Rham--Betti comparison for $X$ and the chosen bases, not on $Z,Y$.
\end{proposition}

We first prove the proposition for cycles with rational coefficients using Hain's theorem on rational mixed Hodge structures. The underlying subvarieties are defined over $\overline{\Q}$ throughout. Hain's theorem expresses the height as the real part of an integral of a relative de Rham class, whose coefficients we control using the real period matrix of $X$. The assertion for cycles with algebraic coefficients then follows by sesquilinearity.

\subsection{The residue class and relative cohomology}
Let $Z,Y$ be disjoint homologically trivial codimension-$r$ cycles with rational coefficients on $X$, and put $U=X\setminus|Z|$ and $Y_0=|Y|$. The codimension of $Z$ allows a bounding chain for $Y$ to be chosen in $U$, while the dimension of $Y_0$ ensures that the relative lift of a class in $F^r$ is unique.

\begin{lemma}\label[lemma]{lem:residue-relative}
\begin{enumerate}[label=(\roman*)]
 \item There is a class $a\in F^rH^{2r-1}_{\mathrm{dR}}(U/\C)$ such that $(2\pi)^{r-1}a\in F^rH^{2r-1}_{\mathrm{dR}}(U/\overline{\Q})$ and, under the de Rham--Betti comparison, $\mathrm{res}(a)=-2\pi i[Z]$ in $H^{2r}_{|Z|}(X,\C)$, where $[Z]\in H^{2r}_{|Z|}(X,\Q)$ is the supported Betti cycle class.
 \item The natural maps
 \[
  H_{2r-2}(U,\Q)\xrightarrow{\ \sim\ }H_{2r-2}(X,\Q),\qquad
  H_{2r-1}(U,\Q)\twoheadrightarrow H_{2r-1}(X,\Q)
 \]
 are an isomorphism and a surjection, respectively. In particular, there is a rational chain $\Gamma$ in $U$ whose boundary is a fundamental cycle for $Y$ on $Y_0$.
 \item The natural map is an isomorphism
 \[
  F^rH^{2r-1}_{\mathrm{dR}}(U,Y_0/\overline{\Q})\xrightarrow{\ \sim\ }F^rH^{2r-1}_{\mathrm{dR}}(U/\overline{\Q}).
 \]
\end{enumerate}
\end{lemma}
\begin{proof}
(i) The Betti localization sequence
\begin{equation}\label{eq:localization}
 H^{2r-1}(X,\Q)\longrightarrow H^{2r-1}(U,\Q)\xrightarrow{\ \mathrm{res}\ }H^{2r}_{|Z|}(X,\Q)\longrightarrow H^{2r}(X,\Q),
\end{equation}
where $H^{2r}_{|Z|}(X,\Q)=H^{2r}(X,U;\Q)$, is exact in the category of mixed Hodge structures \cite[\S3.1 and Chaps.~4--5]{PetersSteenbrink}. The supported de Rham cycle class $\mathrm{cl}^{\mathrm{dR}}_{|Z|}(Z)$ belongs to $F^r$ and maps to the ordinary de Rham cycle class, which vanishes by homological triviality and the de Rham--Betti comparison. By comparison and extension of scalars, the corresponding algebraic de Rham sequence over $\overline{\Q}$ is exact and strict for the Hodge filtration. Thus the supported class lies in the image of the residue map, and strictness gives
\[
 \mathrm{res}\bigl(F^rH^{2r-1}_{\mathrm{dR}}(U/\overline{\Q})\bigr)
 =\operatorname{im}(\mathrm{res})\cap F^rH^{2r}_{|Z|,\mathrm{dR}}(X/\overline{\Q}).
\]
Thus the supported class admits a lift $a_Z\in F^rH^{2r-1}_{\mathrm{dR}}(U/\overline{\Q})$. Under comparison, $\mathrm{res}(a_Z)=(2\pi i)^r[Z]$. Hence $a=-(2\pi i)^{1-r}a_Z$ satisfies
\begin{equation}\label{eq:anorm}
 \mathrm{res}(a)=-2\pi i[Z],
\end{equation}
and $(2\pi)^{r-1}a=-i^{1-r}a_Z$ is defined over $\overline{\Q}$.

(ii) By duality and $\dim|Z|\le r-1$,
\[
 H_k(X,U;\Q)\cong H^{4r-2-k}(|Z|;\Q)=0\qquad\text{for }k\le 2r-1.
\]
The long exact homology sequence of $(X,U)$ gives the two assertions. In particular, $Y$ is homologically trivial in $U$ and hence bounds a rational chain there.

(iii) Since $\dim Y_0\le r-1$, we have $F^rH^j(Y_0,\C)=0$ for all $j$. The assertion follows from the strictness of the long exact cohomology sequence of $(U,Y_0)$ \cite[\S3.1 and Chap.~5]{PetersSteenbrink} and the de Rham--Betti comparison.
\end{proof}

\subsection{The height formula and proof of the period property}
We use the following height formula. A class satisfying its hypotheses will be constructed in the proof of \Cref{prop:height}.

\begin{lemma}\label[lemma]{lem:admissibleheight}
Let $\Gamma$ be a rational chain in $U$ with boundary representing $Y$ on $Y_0$. Suppose that $a'\in F^rH^{2r-1}(U,\C)$ satisfies $\mathrm{res}(a')=-2\pi i[Z]$ and all its periods on $H_{2r-1}(U,\Q)$ are purely imaginary. Let $\alpha$ be its unique lift in $F^rH^{2r-1}(U,Y_0;\C)$, given by \Cref{lem:residue-relative}(iii). Then
\[
 h_X(Z,Y)=\operatorname{Re}\int_\Gamma\alpha.
\]
\end{lemma}
\begin{proof}
We use Hain's biextension theorem \cite[Propositions~3.3.2 and~3.3.12]{Hain}; see also \cite[Introduction, Background for usual cycles]{BurgosGoswamiPearlstein} for the construction for disjoint homologically trivial cycles, which does not require smooth supports. The formula is immediate if $Z=0$ by \Cref{lem:perioddet}, or if $Y=0$ since $\Gamma$ is then a closed chain. Assume both cycles are nonzero. Let $B_0$ be the subquotient of $H^{2r-1}(U,Y_0;\Q)$ obtained by taking the inverse image of $\Q[Z]$ under the residue map and pushing out the kernel of the map to absolute cohomology by integration over $Y$. The latter map is well-defined since $Y$ is homologically trivial in $U$ by \Cref{lem:residue-relative}(ii). Hain's biextension $B_{Z,Y}=B_0(r)$ has weight-graded pieces
\[
 \Q(1),\qquad H^{2r-1}(X,\Q(r)),\qquad \Q(0)
\]
in weights $-2,-1,0$, respectively. The bottom and top pieces are identified by integration over $Y$ and the coefficient of $[Z]$ in the residue, respectively, before the Tate twist.

In the formulation of Hain's theorem in \cite[\S1.3 and Proposition~D.2]{GaoZhang}, the local Green current $g_Z$ is normalized by $\partial\bar\partial g_Z=\pi i\,\delta_Z$. With our convention $\ddc=\frac{i}{2\pi}\partial\bar\partial$, we may take $g_Z=\frac12\mathfrak g_Z^{\mathrm{har}}$. Thus the height of the biextension in Hain's convention is
\[
 \operatorname{ht}(B_{Z,Y})=-\int_Y g_Z=-h_X(Z,Y).
\]

We compute this biextension height using \cite[Theorem~2.9]{BlochJongSertoz}. In the untwisted rational structure of $B_0$, take the coordinate functionals given by integration over $\Gamma$, integration over lifts $\widetilde\gamma_j$ of the $\gamma_j$ to $H_{2r-1}(U,\Q)$, and the coefficient of $[Z]$ in the residue, in that order. These descend to $B_0$: on a class coming from $H^{2r-2}(Y_0)$ the first functional is integration over $Y$, and the other functionals vanish. Their dual basis respects the weight filtration. After the Tate twist, the corresponding rational basis has bottom generator $2\pi i$ in $\Q(1)$ and top generator $1$ in $\Q(0)$, and the coordinates in this basis are unchanged.

The image of $v=-\alpha/(2\pi i)$ in this basis, using the same twist, belongs to $F^0B_{Z,Y,\C}$ and has top coordinate $1$. Its middle coordinates are real since the periods of $a'$ are purely imaginary. Therefore, in the period-matrix formula of \cite[Definition~2.8 and Theorem~2.9]{BlochJongSertoz}, the correction term involving the imaginary parts of the middle coordinates is zero. The bottom coordinate is $\int_\Gamma v$, so
\[
 \operatorname{ht}(B_{Z,Y})
 =-2\pi\operatorname{Im}\int_\Gamma v
 =-\operatorname{Re}\int_\Gamma\alpha.
\]
This yields the asserted equality. The height formula extends from integral to rational cycles by bilinearity, and the period-matrix formula computes the invariant of the underlying real mixed Hodge structure.
\end{proof}

\begin{proof}[Proof of \Cref{prop:height}]
Suppose that $Z,Y$ have rational coefficients. We may assume that both are nonzero. We construct a class satisfying the residue and period conditions of \Cref{lem:admissibleheight}.

Choose $a$ as in \Cref{lem:residue-relative}(i). Consider the dual exact sequences
\[
\begin{array}{ccccc}
 H_{2r}(X,U;\Q)&\xrightarrow{\partial}&H_{2r-1}(U,\Q)&\longrightarrow&H_{2r-1}(X,\Q)\\[4pt]
 \updownarrow&&\updownarrow&&\updownarrow\\[4pt]
 H^{2r}_{|Z|}(X,\Q)&\xleftarrow{\mathrm{res}}&H^{2r-1}(U,\Q)&\longleftarrow&H^{2r-1}(X,\Q),
\end{array}
\]
where the vertical symbols indicate the natural pairings between homology and cohomology. For every $\sigma\in H_{2r}(X,U;\Q)$, \Cref{eq:anorm} gives
\[
 \int_{\partial\sigma}a
 =\langle\mathrm{res}(a),\sigma\rangle
 =-2\pi i\langle[Z],\sigma\rangle\in i\R.
\]
Thus the periods of $a$ on the kernel of $H_{2r-1}(U,\Q)\to H_{2r-1}(X,\Q)$ are purely imaginary. Choose lifts $\widetilde\gamma_j\in H_{2r-1}(U,\Q)$ of the $\gamma_j$ by \Cref{lem:residue-relative}(ii). By \Cref{lem:perioddet}, there is a unique $\xi\in F^rH^{2r-1}(X,\C)$ satisfying
\[
 \operatorname{Re}\int_{\gamma_j}\xi
 =\operatorname{Re}\int_{\widetilde\gamma_j}a
 \qquad(1\le j\le 2h).
\]
Put $a'=a-\xi|_U$. Its residue is unchanged, and its periods have zero real part both on the chosen lifts and on the kernel. Hence $a'$ satisfies the residue and period conditions of \Cref{lem:admissibleheight}.

We show that $(2\pi)^{r-1}\Delta_X a'$ has coefficients in $\Pper$ in an algebraic de Rham basis. Write $\xi=\sum_{i=1}^h(x_i+iy_i)\omega_i$. By \Cref{eq:realpart}, the equations defining $\xi$ become
\[
 \bigl(\operatorname{Re}P_X\mid-\operatorname{Im}P_X\bigr)
 \begin{pmatrix}x\\ y\end{pmatrix}
 =\Bigl(\operatorname{Re}\int_{\widetilde\gamma_j}a\Bigr)_{j=1}^{2h}.
\]
The entries of the matrix are periods, and the right-hand side multiplied by $(2\pi)^{r-1}$ belongs to $\Pper^{2h}$ by \Cref{lem:residue-relative}(i). Since the determinant of the matrix is $\Delta_X$, Cramer's rule expresses each of $(2\pi)^{r-1}\Delta_X x_i$ and $(2\pi)^{r-1}\Delta_X y_i$ as a determinant with period entries, by replacing a column with the scaled right-hand side. Thus
\[
 (2\pi)^{r-1}\Delta_X(x_i+iy_i)\in\Pper\qquad(1\le i\le h).
\]
Hence $(2\pi)^{r-1}\Delta_X a'$ has coefficients in $\Pper$ in a $\overline{\Q}$-basis of $F^rH^{2r-1}_{\mathrm{dR}}(U/\overline{\Q})$. By \Cref{lem:residue-relative}(iii), the same holds for $(2\pi)^{r-1}\Delta_X\alpha$ in a $\overline{\Q}$-basis of $F^rH^{2r-1}_{\mathrm{dR}}(U,Y_0/\overline{\Q})$, where $\alpha$ is the unique relative lift of $a'$.

By \Cref{lem:residue-relative}(ii), choose a rational chain $\Gamma$ in $U$ with boundary representing $Y$ on $Y_0$. Integrals of algebraic relative de Rham classes over $\Gamma$ are periods of $(U,Y_0)$ \cite[\S2]{HMS}. By \Cref{lem:admissibleheight} and the stability of $\Pper$ under taking real parts,
\[
 (2\pi)^{r-1}\Delta_X h_X(Z,Y)
 =\operatorname{Re}\int_\Gamma (2\pi)^{r-1}\Delta_X\alpha\in\Pper.
\]

\textit{Algebraic coefficients.} The cycle class map on the rational span of the irreducible components of each cycle is defined over $\Q$. Hence its kernel commutes with extension of scalars to $\overline{\Q}$. Thus we can write
\[
 Z=\sum_k c_k Z^{(k)},\qquad Y=\sum_l d_l Y^{(l)},\qquad c_k,d_l\in\overline{\Q},
\]
where $Z^{(k)}$ and $Y^{(l)}$ are rational homologically trivial cycles supported in $|Z|$ and $|Y|$, respectively. By sesquilinearity,
\[
 h_X(Z,Y)=\sum_{k,l}c_k\overline{d_l}\,h_X(Z^{(k)},Y^{(l)}).
\]
The assertion follows from the rational case, with the same denominator.
\end{proof}

\section[Proof of Theorem A]{Proof of \texorpdfstring{\Cref{thm:main}}{Theorem A}}\label{sec:pet}
\subsection{Petersson pairings and periods}
\begin{proposition}\label[proposition]{prop:petersson}
For $a\in M(K)_{\overline{\Q}}$ and $b\in S(K)_{\overline{\Q}}$,
\[
 (2\pi)^{2D}\langle a,b\rangle_{\pet}\in\Pper.
\]
\end{proposition}
\begin{proof}
Recall that $D=dr^2=\dim_{\C}\mathfrak H$. In the classical coordinates $\tau_u=X_u+iY_u$ of \Cref{sec:globaldata}, the hyperbolic measure at each real place $u$ is $2^{-r(r+1)}(\det Y_u)^{-2r}\,dX_u\,dY_u$, as in \Cref{sec:notation}. By the definition of the classical functions and since $n=2r$, the factor $\prod_{u\mid\infty}(\det Y_u)^n$ in $a(g)\overline{b(g)}$ cancels the determinant factors in the hyperbolic measure. Thus the classical formula for the Petersson pairing (cf. \cite[\S17]{Ikeda}) gives
\[
 \langle a,b\rangle_{\pet}
 = c\sum_{g_{\mathrm f}}\int_{\Gamma_{g_{\mathrm f}}\backslash\mathfrak H}
 a_{g_{\mathrm f}}(\tau)\overline{b_{g_{\mathrm f}}(\tau)}
 \prod_{u\mid\infty}dX_u\,dY_u,
\]
where the sum is over the representatives in \Cref{sec:globaldata} and $c\in\overline{\Q}^{\times}$ includes the rational finite-level volume and the archimedean measure normalization.
By the definition of $\omega_{a,g_{\mathrm f}}$ in \Cref{sec:globaldata},
\[
 \omega_{a,g_{\mathrm f}}\wedge\overline{\omega_{b,g_{\mathrm f}}}
 =(2\pi)^{2D}a_{g_{\mathrm f}}(\tau)
 \overline{b_{g_{\mathrm f}}(\tau)}
 \,dt_1\wedge\cdots\wedge dt_D
 \wedge d\bar t_1\wedge\cdots\wedge d\bar t_D.
\]
The coordinate volume forms in these two displays differ by a nonzero algebraic scalar. Hence, for some $c'\in\overline{\Q}^{\times}$,
\[
 (2\pi)^{2D}\langle a,b\rangle_{\pet}
 =c'\sum_{g_{\mathrm f}}\int_{\Gamma_{g_{\mathrm f}}\backslash\mathfrak H}
 \omega_{a,g_{\mathrm f}}\wedge\overline{\omega_{b,g_{\mathrm f}}}.
\]
By \Cref{prop:algebraicforms}(i)--(ii), the forms on the right are algebraic, with $\omega_{a,g_{\mathrm f}}$ logarithmic and $\omega_{b,g_{\mathrm f}}$ regular on a smooth toroidal compactification. Thus $\omega_{a,g_{\mathrm f}}\wedge\overline{\omega_{b,g_{\mathrm f}}}$ is an algebraic differential form on the underlying real algebraic variety. The integrals are absolutely convergent since $b$ is cuspidal, and their domains are semialgebraic over the real algebraic numbers. They are therefore periods (\cite[\S1.1]{KZ}).
\end{proof}

\subsection{Fourier coefficients and proof of Theorem A}\label{sec:extraction}
\begin{theorem}\label[theorem]{thm:denominator}
With $L$ and $X_{L,u}$ as in \Cref{sec:cycles}, put
\[
 \Delta=\prod_{u\mid\infty}\Delta_{X_{L,u}}.
\]
Then
\begin{equation}\label{eq:main}
 (2\pi)^{2D+r-1}\Delta\,L'(1/2,\Pi)\in\Pper.
\end{equation}
\end{theorem}

\begin{proof}
Recall that $D=dr^2$. For each $X_{L,u}$ choose the bases in \Cref{eq:delta}. By \Cref{cor:doublingalg}, it suffices to prove
\[
 (2\pi)^{2D+r-1}\Delta\frac{D_f(\Phi)}{\|f\|_{\pet}^2}\in\Pper.
\]
By the definition of $D_f(\Phi)$, \Cref{lem:orth} and absolute convergence,
\[
 D_f(\Phi)=\langle F_f,f\rangle_{\pet}
 =\iint_{[G]^2}\bar f(g_1)f(g_2)\widetilde E(g_1,g_2;\Phi)\,dg_1dg_2.
\]
We expand $\widetilde E(\cdot,\cdot;\Phi)$ in an algebraic basis of modular forms and use the period property of its Fourier coefficients together with the algebraicity of the normalized Petersson pairing on $\pi$.

By \Cref{lem:algebraicf}, choose a $\overline{\Q}$-basis $f_1,\ldots,f_m$ of $M(K)_{\overline{\Q}}$ such that $f_1,\ldots,f_t$ form a basis of $\pi\cap S(K)_{\overline{\Q}}$. By \Cref{thm:kernel}(iii), we may write
\[
 \widetilde E(g_1,g_2;\Phi)=\sum_{i,j=1}^{m}c_{ij}f_i(g_1)\overline{f_j(g_2)},
\]
with $c_{ij}\in\C$.

By \Cref{thm:kernel}(ii), the Fourier coefficients of the classical functions $\widetilde E_{g_{1,\mathrm f},g_{2,\mathrm f}}(\tau_1,\tau_2;\Phi)$ are the numbers $b(T_1,T_2;g_{1,\mathrm f},g_{2,\mathrm f})$ in \Cref{eq:classcoeff}. The finite-place coefficients $a_{\mathrm{fin}}(T_1,T_2;g_{1,\mathrm f},g_{2,\mathrm f})$ are periods by \Cref{cor:finite}. By \Cref{prop:height}, each height in the archimedean sum in \Cref{eq:classcoeff} becomes a period after multiplication by $(2\pi)^{r-1}\Delta_{X_{L,u}}$. Since $w_L$ is rational by \Cref{eq:wL} and each $\Delta_{X_{L,u}}$ is a period by \Cref{lem:perioddet}, we obtain
\[
 (2\pi)^{r-1}\Delta\,b(T_1,T_2;g_{1,\mathrm f},g_{2,\mathrm f})\in\Pper.
\]

Since the Fourier coefficients of the $f_i$ at the representatives in $\mathcal C$ are algebraic and determine the modular forms, each $c_{ij}$ is a $\overline{\Q}$-linear combination of finitely many Fourier coefficients of $\widetilde E(\cdot,\cdot;\Phi)$. Therefore
\[
 (2\pi)^{r-1}\Delta c_{ij}\in\Pper
 \qquad(1\le i,j\le m).
\]

Integrating the expansion of $\widetilde E(g_1,g_2;\Phi)$ against $f(g_2)$ gives
\[
 F_f=\sum_{i,j=1}^{m}c_{ij}\langle f,f_j\rangle_{\pet}f_i.
\]
By \Cref{lem:orth}, $F_f\in\pi\cap S(K)$, so the coefficients of $f_i$ for $i>t$ in this expansion vanish. Pairing with $f$ and dividing by its Petersson norm squared gives
\[
 \frac{D_f(\Phi)}{\|f\|_{\pet}^2}
 =\sum_{i=1}^{t}\sum_{j=1}^{m}c_{ij}
 \frac{\langle f_i,f\rangle_{\pet}}{\|f\|_{\pet}^2}
 \langle f,f_j\rangle_{\pet}.
\]
For $1\le i\le t$, the factor $\langle f_i,f\rangle_{\pet}/\|f\|_{\pet}^2$ is algebraic by \Cref{lem:algebraicf}. For every $j$, $(2\pi)^{2D}\langle f,f_j\rangle_{\pet}\in\Pper$ by \Cref{prop:petersson} and stability of $\Pper$ under complex conjugation. Consequently,
\[
 (2\pi)^{2D+r-1}\Delta\frac{D_f(\Phi)}{\|f\|_{\pet}^2}\in\Pper.\qedhere
\]
\end{proof}

Since each $\Delta_{X_{L,u}}$ is a nonzero period by \Cref{lem:perioddet}, \Cref{thm:main} follows from \Cref{thm:denominator}.

One may ask whether $\Delta$ can be replaced by determinants of real period matrices on the summands of middle-degree cohomology selected by the corresponding Hecke eigensystems, in a form independent of the level $L$. This would require a refinement of the height calculation in \Cref{sec:height} compatible with the Hecke projectors. We do not pursue this here. The exponent of $2\pi$ is not asserted to be optimal.

\end{document}